\pdfoutput=1
\documentclass[11pt]{article}
\usepackage[margin=1in]{geometry}
\usepackage[T1]{fontenc}
\usepackage{lmodern,microtype}
\usepackage{amsmath,amssymb,amsthm,mathtools}
\usepackage{booktabs}
\usepackage{xcolor}
\usepackage{tikz}
\usetikzlibrary{arrows.meta,shapes.misc,calc}
\usepackage[colorlinks=true,linkcolor=blue!50!black,citecolor=blue!50!black,urlcolor=blue!50!black,bookmarksnumbered=true]{hyperref}
\usepackage{bookmark}
\hypersetup{pdftitle={Polynomial one-arm decay for the critical Ising model in dimension three},pdfauthor={Yan Ru Pei},pdfkeywords={Ising model, FK-Ising model, random-cluster model, one-arm probability, critical magnetization, two-arm event, uniqueness of the infinite cluster, random currents}}
\newtheorem{theorem}{Theorem}[section]
\newtheorem{proposition}[theorem]{Proposition}
\newtheorem{lemma}[theorem]{Lemma}
\newtheorem{corollary}[theorem]{Corollary}
\theoremstyle{definition}
\newtheorem{definition}[theorem]{Definition}
\theoremstyle{remark}
\newtheorem{remark}[theorem]{Remark}

\numberwithin{equation}{section}
\newcommand{\Z}{\mathbb Z}

\newcommand{\N}{\mathbb N}
\newcommand{\Pp}{\mathbb P}
\newcommand{\E}{\mathbb E}
\newcommand{\1}{\mathbf 1}
\newcommand{\cA}{\mathcal A}
\newcommand{\cE}{\mathcal E}
\newcommand{\cF}{\mathcal F}
\newcommand{\cG}{\mathcal G}
\newcommand{\cH}{\mathcal H}
\newcommand{\cK}{\mathcal K}
\newcommand{\cT}{\mathcal T}
\newcommand{\lr}{\leftrightarrow}

\newcommand{\Lam}{\Lambda}
\newcommand{\la}{\langle}
\newcommand{\ra}{\rangle}

\newcommand{\PL}{\mathbf P_{\!L}}
\newcommand{\stle}{\le_{\mathrm{st}}}
\newcommand{\paperdoi}{10.5281/zenodo.24267202}
\newcommand{\ratedoi}{10.5281/zenodo.24263987}
\makeatletter\g@addto@macro\bfseries{\boldmath}\makeatother

\title{Polynomial one-arm decay for the critical Ising model\\ in dimension three}
\author{Yan Ru Pei\\[0.3em]\small\href{mailto:yanrpei@gmail.com}{\texttt{yanrpei@gmail.com}}}
\date{November 2026\\[0.3em]\small\href{https://doi.org/\paperdoi}{doi:\paperdoi}}

\begin{document}
\maketitle

\begin{abstract}
We prove that the one-arm probability of the critical FK-Ising model on $\mathbb Z^d$, $d\ge3$,
decays polynomially: $\phi_{\beta_c}[0\leftrightarrow\partial\Lambda_N]\le CN^{-c}$ in infinite volume,
and $\phi^1_{\Lambda_N,\beta_c}[0\leftrightarrow\partial\Lambda_N]\le CN^{-c'}$ for the wired measure, a
probability equal to the plus-boundary magnetization $\langle\sigma_0\rangle^+_{\Lambda_{N-1},\beta_c}$
at the centre of a box. We also prove $\langle\sigma_0\rangle_{\beta_c,h}\le Ch^{c''}$ and that wired
and free edge densities in a box of radius $2n$ differ by at most a negative power of $n$ at every
edge of the box of radius $n$. For $d\ge4$ sharper forms of all four bounds are due to van
Engelenburg, Garban, Panis and Severo and, for the field, to Aizenman and Fern\'andez ($h^{1/3}$, with
a logarithm when $d=4$); for $d=3$ both one-arm bounds were stated as open by van Engelenburg et
al. The key input is quantitative uniqueness: for the free FK-Ising measure, in every dimension
$d\ge2$ and at every inverse temperature $\beta$, the endpoints of an edge at the centre of a box of
radius $m$ lie in two distinct clusters of the box that both reach its boundary with probability at
most $C_\beta(\ln m/m)^{1/2}$. Following Hutchcroft, we run the
Aizenman--Kesten--Newman argument, as given by Gandolfi--Grimmett--Russo and Cerf, conditionally on
the Edwards--Sokal spins. A reduction of Cerf, with the Simon--Lieb inequality in place of
independence, passes from two distant points to an edge; the plus case uses double random currents
and an inequality of Aizenman, Duminil-Copin and Sidoravicius. The exponents are explicit and very
small ($c<1/68$, $c'<1/88128$ for $d=3$); only the infrared bound uses $d\ge3$. For Bernoulli site
percolation the same scheme, implicit in work of Cerf, shows that polynomial decay of the
critical two-point function along an axis implies polynomial one-arm decay.
\end{abstract}

\section{Introduction}\label{sec:intro}

\subsection{The problem}\label{sec:problem}

Let $d\ge2$. For $x\in\Z^d$ write $|x|=\max_i|x_i|$, and $x\sim y$ if $x$ and $y$ are nearest
neighbours. For a finite set $\Lam\subset\Z^d$ let $E(\Lam)$ be the set of nearest-neighbour edges with
both endpoints in $\Lam$, and let $\partial\Lam$ be the set of vertices of $\Lam$ that have a neighbour
outside $\Lam$. Let $\Lam_n=[-n,n]^d\cap\Z^d$.

The \emph{Ising model} on $\Lam$ at inverse temperature $\beta\ge0$ with free boundary condition is
the probability measure on $\{-1,+1\}^\Lam$ with expectation
\[
\la F\ra_{\Lam,\beta}=\frac1{Z_{\Lam,\beta}}\sum_{\sigma\in\{\pm1\}^\Lam}F(\sigma)
\exp\Bigl(\beta\sum_{xy\in E(\Lam)}\sigma_x\sigma_y\Bigr).
\]
The model with plus boundary condition, $\la\cdot\ra^+_{\Lam,\beta}$, is obtained by freezing all
spins outside $\Lam$ to $+1$, that is, by adding
$\beta\sum_{x\in\Lam}\#\{y\notin\Lam:y\sim x\}\,\sigma_x$ to the exponent. Both measures have limits
$\la\cdot\ra_\beta$ and $\la\cdot\ra^+_\beta$ as $\Lam\uparrow\Z^d$, and the critical inverse
temperature is $\beta_c=\inf\{\beta:\la\sigma_0\ra^+_\beta>0\}\in(0,\infty)$;
see~\cite[Chapter~3]{FV}. The phase transition is continuous, $\la\sigma_0\ra^+_{\beta_c}=0$, in every
dimension~\cite{Yang1952,AizenmanFernandez1986,ADCS}; the case $d=3$ is the theorem of Aizenman,
Duminil-Copin and Sidoravicius~\cite{ADCS}. Since $\la\sigma_0\ra^+_{\Lam_N,\beta}$ decreases to
$\la\sigma_0\ra^+_\beta$, continuity says that the magnetization at the centre of a box with plus
boundary condition, $\la\sigma_0\ra^+_{\Lam_N,\beta_c}$, tends to $0$ as $N\to\infty$. This paper is about
the rate.

The question is usually phrased through the \emph{FK-Ising model}. For a finite subgraph $G=(V,E)$
of $\Z^d$ and a boundary condition $\xi\in\{0,1\}^{E(\Z^d)\setminus E}$, it is the probability measure
on $\{0,1\}^E$
\begin{equation}\label{eq:fk}
\phi^\xi_{G,\beta}[\omega]=\frac{1}{Z^\xi_{G,\beta}}\,2^{k^\xi(\omega)}\prod_{e\in E}\bigl(e^{2\beta}-1\bigr)^{\omega_e},
\end{equation}
where $k^\xi(\omega)$ is the number of connected components of the graph with vertex set $\Z^d$ and
edge set $\{e:(\omega\vee\xi)_e=1\}$ that meet $V$. The free and wired measures $\phi^0_{G,\beta}$ and
$\phi^1_{G,\beta}$ correspond to $\xi\equiv0$ and $\xi\equiv1$, and we identify a set $\Lam$ with the
graph $(\Lam,E(\Lam))$. The infinite-volume limits $\phi^0_\beta$ and $\phi^1_\beta$ of
$\phi^0_{\Lam_M,\beta}$ and $\phi^1_{\Lam_M,\beta}$ exist and coincide for every
$\beta$~\cite{Bodineau2006,ADCS,Raoufi2020}; we write $\phi_\beta$ for this measure. Edges with
$\omega_e=1$ are \emph{open}, the connected components of the open edges are \emph{clusters}, and
$x\lr y$ means that $x$ and $y$ are in the same cluster. The Edwards--Sokal coupling~\cite{ES}
(Lemma~\ref{lem:ES}) turns connection probabilities into spin correlations:
\begin{equation}\label{eq:es-intro}
\phi^0_{\Lam,\beta}[x\lr y]=\la\sigma_x\sigma_y\ra_{\Lam,\beta},\qquad
\phi^1_{\Lam_N,\beta}[0\lr\partial\Lam_N]=\la\sigma_0\ra^+_{\Lam_{N-1},\beta},
\end{equation}
so that $\phi_{\beta_c}[0\lr\infty]=\la\sigma_0\ra^+_{\beta_c}=0$. The two \emph{one-arm probabilities}
$\phi_{\beta_c}[0\lr\partial\Lam_N]$ and $\phi^1_{\Lam_N,\beta_c}[0\lr\partial\Lam_N]$ therefore tend to
$0$, and the first is at most the second~\cite[p.~13]{vEGPS}.

Van Engelenburg, Garban, Panis and Severo~\cite{vEGPS} determined how fast in high dimensions. For
the wired measure the one-arm probability is of order $1/N$ when $d>4$, and is $1/N$ up to powers of
$\log N$ when $d=4$; for the infinite-volume measure it is of order $N^{-2}$ when $d>6$, with a
logarithmic correction when $d=6$, lies between $cN^{-3/2}$ and $C/N$ when $d=5$, and is again $1/N$
up to powers of $\log N$ when $d=4$ \cite[Theorems~1.2, 1.4, 1.7, 1.8, 1.10, 1.11]{vEGPS}, the upper
bound for $d=5$ coming from the wired one through the comparison recalled above. In dimension three
they prove lower bounds (one of them conditional), and they write that a polynomial upper bound on $\phi_{\beta_c}[0\lr\partial\Lam_n]$, or on
$\phi^1_{\Lam_n,\beta_c}[0\lr\partial\Lam_n]$, for $d=3$ ``remains an open
problem''~\cite[p.~8]{vEGPS}. We prove both bounds.

\subsection{Main results}\label{sec:main}

\begin{theorem}[Infinite-volume measure]\label{thm:A}
Let $d\ge3$. There are constants $C<\infty$ and $c>0$, depending only on $d$, such that for every
$N\ge1$,
\[
\phi^0_{\beta_c}[0\lr\partial\Lam_N]\le CN^{-c}.
\]
One can take any $c<\dfrac{d-2}{4(7d-4)}$; for $d=3$, any $c<1/68$.
\end{theorem}

Since $\phi^0_{\beta_c}=\phi^1_{\beta_c}=\phi_{\beta_c}$, this is a bound on
$\phi_{\beta_c}[0\lr\partial\Lam_N]$. The proof works with the free measure and does not use this
equality.

\begin{theorem}[Plus boundary condition]\label{thm:B}
Let $d\ge3$. There are constants $C<\infty$ and $c'>0$, depending only on $d$, such that for every
$N\ge1$,
\[
\la\sigma_0\ra^+_{\Lam_N,\beta_c}\le CN^{-c'}
\qquad\text{and}\qquad
\phi^1_{\Lam_N,\beta_c}[0\lr\partial\Lam_N]=\la\sigma_0\ra^+_{\Lam_{N-1},\beta_c}\le CN^{-c'}.
\]
One can take any $c'<\dfrac{d-2}{64\,d\,(7d-4)(10d-3)}$; for $d=3$, any $c'<1/88128$.
\end{theorem}

Here $\Lam_0=\{0\}$. The identity in Theorem~\ref{thm:B} is the Edwards--Sokal coupling for the wired
measure: all vertices of $\partial\Lam_N$ are wired together, so the spins that remain free are those
of $\Lam_N\setminus\partial\Lam_N=\Lam_{N-1}$ (Lemma~\ref{lem:ES}). The identity appears
in~\cite[(1.5), (1.7)]{vEGPS} with $\Lam_N$ in place of $\Lam_{N-1}$ on the right; the two versions
differ by one boundary layer, which, for the statements used here, affects only constants.

Theorem~\ref{thm:B} implies a bound of the form of Theorem~\ref{thm:A} with the exponent $c'$,
because $\phi_{\beta_c}[0\lr\partial\Lam_N]\le\phi^1_{\Lam_N,\beta_c}[0\lr\partial\Lam_N]$. We state
Theorem~\ref{thm:A} separately because its proof is short and uses no random currents, because its
exponent is much better, and because its ingredients are used again for Theorem~\ref{thm:B}.

The next statement is a consequence of Theorem~\ref{thm:B}, and the one after it is the main
step of the proof of Theorem~\ref{thm:B}. Let $\la\cdot\ra_{\beta,h}$ be the infinite-volume Ising measure with a magnetic field $h\ge0$, the limit of
the finite-volume measures with weights
$\exp(\beta\sum_{xy}\sigma_x\sigma_y+h\sum_x\sigma_x)$.

\begin{corollary}[Critical magnetization in a field]\label{cor:C}
Let $d\ge3$. There are constants $C<\infty$ and $c''>0$, depending only on $d$, such that
\[
\la\sigma_0\ra_{\beta_c,h}\le Ch^{c''}\qquad\text{for all }h\in(0,1].
\]
One can take $c''=c'/(2+c')$ for every $c'$ allowed in Theorem~\ref{thm:B}.
\end{corollary}

\begin{proposition}[Mixing of the nearest-neighbour energy]\label{prop:D}
Let $d\ge3$. There are constants $C<\infty$ and $c>0$, depending only on $d$, such that for all
$n\ge1$ and every edge $e\in E(\Lam_n)$,
\[
0\le\phi^1_{\Lam_{2n},\beta_c}[\omega_e=1]-\phi^0_{\Lam_{2n},\beta_c}[\omega_e=1]\le Cn^{-c}.
\]
One can take any $c<\dfrac{1}{8(10d-3)}$; for $d=3$, any $c<1/216$.
\end{proposition}

By the Edwards--Sokal coupling, Proposition~\ref{prop:D} is a statement about the nearest-neighbour
correlation $\la\sigma_x\sigma_y\ra$, the energy density: its values under plus and free boundary
conditions on a box differ by at most $Cn^{-c}$ at distance $n$ from the boundary. The quantity
bounded in Proposition~\ref{prop:D} is the one whose decay rate defines the mixing-rate exponent
of Duminil-Copin and Manolescu~\cite{DCM22}, as formulated in~\cite[(1.14)]{vEGPS}; the proposition
says that this exponent, if it exists, is positive for $d=3$.

The proofs of all four statements rest on a bound of independent interest, which holds in every
dimension and at every temperature. For a finite set $Q\subset\Z^d$ and a configuration $\omega$
defined at least on $E(Q)$, the \emph{clusters of $\omega$ in $Q$} are the connected components of
the graph $(Q,\{e\in E(Q):\omega_e=1\})$, and a \emph{boundary cluster of $Q$} is a cluster of
$\omega$ in $Q$ that meets $\partial Q$. Let $e_1,\dots,e_d$ be the coordinate unit vectors.

\begin{definition}\label{def:twoarm}
For $m\ge1$ and $i\in\{1,\dots,d\}$, let $\cA^{(i)}_2(m)$ be the event that $0$ and $e_i$ lie in two
distinct boundary clusters of $\Lam_m$.
\end{definition}

On $\cA^{(i)}_2(m)$ the edge $\{0,e_i\}$ is closed and from each of its endpoints an open path runs to
$\partial\Lam_m$ inside $\Lam_m$, the two paths lying in different clusters of the configuration
restricted to the box: a \emph{two-arm event}, in the sense of~\cite{Cerf2015}.

\begin{theorem}[Two arms at an edge]\label{thm:twoarm}
Let $d\ge2$, $\beta>0$ and $p=1-e^{-2\beta}$. There is a constant $\kappa=\kappa(d,p)<\infty$,
bounded for $p$ in compact subsets of $(0,1)$, such that for all $m\ge2$ and all
$i\in\{1,\dots,d\}$,
\[
\phi^0_\beta\bigl[\cA^{(i)}_2(m)\bigr]\le\kappa\sqrt{\frac{\ln m}{m}}.
\]
\end{theorem}

Theorem~\ref{thm:twoarm} also bounds the probability that $0$ and $e_i$ lie in two distinct
clusters of the whole configuration that both meet $\partial\Lam_m$, since this event is contained in
$\cA^{(i)}_2(m)$.

\subsection{Earlier work}\label{sec:related}

\paragraph{One-arm probabilities of the Ising model.}
For $d=2$ the one-arm exponent equals $1/8$ for both boundary conditions; this combines exact
computations~\cite{Wu1966,McCoyWu} with Russo--Seymour--Welsh theory~\cite{DCHN11},
see~\cite[p.~8]{vEGPS}. For $d\ge4$ the results of~\cite{vEGPS} quoted above
give polynomial upper bounds, sharp up to constants for the wired measure when $d>4$; their proofs
use mean-field inputs that are not available for $d=3$. In the other direction,
$\phi^1_{\Lam_N,\beta_c}[0\lr\partial\Lam_N]\ge c/N$ in every dimension~\cite[Theorem~1.1]{vEGPS}, a
bound which for $d=3$ goes back to Tasaki~\cite{Tasaki1987}, as noted there. With
Theorem~\ref{thm:B} this gives, for $d=3$,
\[
cN^{-1}\le\la\sigma_0\ra^+_{\Lam_N,\beta_c}\le CN^{-c'} .
\]
For the infinite-volume measure in $d=3$, a lower bound $N^{-5/4+o(1)}$ is proved
in~\cite[Theorem~1.12]{vEGPS} under the assumption that the exponent of the critical two-point
function exists. The corresponding statements for the magnetization in a field are
$\la\sigma_0\ra_{\beta_c,h}\ge ch^{1/3}$ in every dimension~\cite{ABF87,DCT} and, for $d\ge4$, the matching
upper bound $\la\sigma_0\ra_{\beta_c,h}\le Ch^{1/3}$, with an extra factor $|\log h|$ when $d=4$, which
is~\cite[(1.10) and (1.13)]{AizenmanFernandez1986}, quoted in~\cite[(1.38)]{vEGPS}. Their method
requires the bubble diagram to diverge more slowly than $(\beta_c-\beta)^{-1/3}$, which the infrared
bound gives only above dimension $3\frac12$, and it gives nothing for
$d=3$~\cite[p.~397]{AizenmanFernandez1986}. We are not aware of an earlier upper bound of the form $Ch^{c''}$ in
dimension three, nor of an earlier polynomial bound in Proposition~\ref{prop:D} for $d=3$; for
$d\ge4$ the latter is~\cite[Corollary~1.6]{vEGPS}, with the exponent $2$, up to a logarithmic
factor when $d=4$.

\paragraph{Two-arm events and uniqueness.}
Aizenman, Kesten and Newman~\cite{AKN} proved the uniqueness of the infinite cluster of Bernoulli
percolation by an argument that is quantitative; Gandolfi, Grimmett and Russo~\cite{GGR} gave a
short version of it. Cerf~\cite{Cerf2015} extracted from it a polynomial bound for site
percolation, $\kappa\ln n/\sqrt n$ for the two-arm event in a box of radius
$n$~\cite[Proposition~5.3]{Cerf2015}. He also bounded the probability that two given points of a
box lie in distinct clusters crossing a larger box by the probability of the two-arm event at a
single site, times a factor that is polynomial in the size of the box and inversely proportional
to the probability that the two points are connected~\cite[Lemma~7.2]{Cerf2015}. These arguments
use independence. For translation-invariant dependent models with finite energy and the FKG lattice
condition, which include the random-cluster model with cluster weight $q\ge1$, Duminil-Copin, Ioffe
and Velenik~\cite{DIV} proved the bound $c(\log n)^{-d/2}$ for two arms at an edge by a quantitative
version of the argument of Burton and Keane~\cite{BurtonKeane}. For $q=2$ and $d\ge3$,
Theorem~\ref{thm:twoarm} gives a polynomial bound for the larger, box-restricted event; for $d=2$ and
$1\le q\le4$, \cite[Theorem~2.4]{DIV} already gives $C/n^2$.

The mechanism behind Theorem~\ref{thm:twoarm} is due to Hutchcroft~\cite{Hutchcroft2020}. He proved
an inequality of Aizenman--Kesten--Newman type for percolation in a random environment on
unimodular transitive graphs, with no positive-association
hypothesis~\cite[Theorem~3.1, Corollary~3.2]{Hutchcroft2020}, and observed that the random-cluster
model with $q\ge1$ is such a percolation: after colouring each cluster red independently with
probability $1/q$, the red clusters form, conditionally on the set of red vertices, a Bernoulli
percolation on the edges of that set~\cite[\S3.3]{Hutchcroft2020}, a colouring that goes back
to~\cite{BGJ}. His applications concern
transitive graphs that are nonamenable or of exponential growth. His inequality concerns an edge whose endpoints lie in distinct clusters of the whole
configuration, and it is expressed through the volumes of these clusters. The reduction from far
pairs to edges that we need produces clusters of the configuration restricted to a box, which may
be joined outside the box, and for this we need the box-restricted event of Cerf. What we do is to
run Cerf's form of the argument, in a finite box, conditionally on the Edwards--Sokal spins.

\subsection{Idea of the proof}\label{sec:ideas}

\begin{figure}[tp]
\centering
\newcommand*{\rmloc}[1]{\\[1pt]{\tiny\color{black!75}#1}}%
\begin{NoHyper}%
\begin{tikzpicture}[
  x=1cm, y=1cm, font=\scriptsize,
  execute at begin node={\thickmuskip=5mu\medmuskip=4mu\relax},
  >={Stealth[length=1.5mm,width=1.1mm]},
  thmlook/.style={fill=black!80, draw=black, line width=0.8pt},
  ourslook/.style={rounded corners=1.3mm, fill=black!16, draw=black, line width=0.6pt},
  knownlook/.style={fill=white, draw=black, line width=0.4pt},
  redolook/.style={fill=white, draw=black, line width=0.45pt,
    path picture={\draw[black, line width=0.45pt]
      ([shift={(1.6pt,1.6pt)}]path picture bounding box.south west) rectangle
      ([shift={(-1.6pt,-1.6pt)}]path picture bounding box.north east);}},
  toollook/.style={rounded rectangle, fill=black!9, draw=black, line width=0.6pt},
  box/.style={rectangle, align=center, text width=2.95cm, inner xsep=1.2pt, inner ysep=1.5pt,
    minimum height=0.95cm},
  wide/.style={text width=4.6cm},
  thm/.style={box, wide, thmlook, text=white, font=\scriptsize\bfseries},
  ours/.style={box, ourslook},
  known/.style={box, knownlook},
  redo/.style={box, redolook, inner xsep=2.6pt, inner ysep=2.8pt},
  tool/.style={toollook, align=center, inner sep=2.5pt, minimum height=0.5cm},
  sw/.style={rectangle, minimum width=0.5cm, minimum height=0.3cm, inner sep=0pt},
  lg/.style={anchor=west, inner sep=2pt, text height=1.6ex, text depth=0.3ex},
  use/.style={->, line width=0.5pt, draw=black!80},
  band/.style={->, line width=0.9pt, draw=black!45},
  col/.style={rounded corners=2.5mm, fill=black!3, draw=black!30, line width=0.4pt},
]
\draw[col] (0.00,0.85) rectangle (7.90,-7.05);
\draw[col] (8.25,0.85) rectangle (16.45,-7.05);
\node[thm] (T1) at (3.95,0) {Theorem~\ref{thm:A}\\ $\phi_{\beta_c}[0\lr\partial\Lam_N]\le CN^{-c}$};
\node[thm] (T2) at (12.35,0) {Theorem~\ref{thm:B}, Corollary~\ref{cor:C}\\ $\la\sigma_0\ra^+_{\Lam_N,\beta_c}\le CN^{-c'}$};
\node[redo, wide] (FP) at (3.95,-2.0) {Two distinct boundary clusters at\\ $0$ and $se_1$: reduction to an edge\rmloc{\cite[Lem.~7.2]{Cerf2015}; here Prop.~\ref{prop:far}}};
\node[ours] (CC) at (1.95,-4.0) {Connection in the\\ complement of two clusters\rmloc{Simon--Lieb twice; Lem.~\ref{lem:complement}}};
\node[redo] (TA) at (5.95,-4.0) {Two arms at an edge,\\ FK-Ising\rmloc{\cite{Hutchcroft2020}, \cite[Prop.~5.3]{Cerf2015}; here Thm~\ref{thm:twoarm}}};
\node[redo] (LB) at (1.95,-6.0) {Two-point lower\\ bound in a box\rmloc{\cite[Lem.~6.1]{Cerf2015}; here Lem.~\ref{lem:lower}}};
\node[redo] (G1) at (5.95,-6.0) {Bernoulli percolation\\ in a fixed environment\rmloc{\cite{GGR}, \cite[\S\S3--5]{Cerf2015}; Lem.~\ref{lem:ggr}}};
\draw[use] (FP) -- (FP |- T1.south);
\draw[use] (CC.north) -- (CC.north |- FP.south);
\draw[use] (TA.north) -- (TA.north |- FP.south);
\draw[use] (LB) -- (CC);
\draw[use] (G1) -- (TA);
\node[ours] (LM) at (10.35,-2.0) {Local mixing by a\\ monotone coupling\rmloc{Lem.~\ref{lem:local}}};
\node[ours] (EM) at (14.35,-2.0) {Mixing of the\\ nearest-neighbour energy\rmloc{Prop.~\ref{prop:D}, Lem.~\ref{lem:energy}}};
\node[known] (AD) at (10.35,-4.0) {Energy difference $\le$\\ ghost connection\rmloc{\cite[(3.10)]{ADCS}; Lem.~\ref{lem:adcs}}};
\node[redo] (GH) at (14.35,-4.0) {Ghost connection,\\ average over the bulk\rmloc{\cite[(3.4)]{ADCS}; here Lem.~\ref{lem:bulk}}};
\node[redo] (TC) at (10.35,-6.0) {Two arms at an edge,\\ double currents\rmloc{\cite[Prop.~5.3]{Cerf2015}; here Lem.~\ref{lem:twoarm-rc}}};
\node[redo] (FC) at (14.35,-6.0) {Reduction to an edge,\\ double currents\rmloc{\cite[Lem.~7.2]{Cerf2015}; here Lem.~\ref{lem:far-rc}}};
\draw[use] (LM) -- (LM |- T2.south);
\draw[use] (EM.west) -- (LM.east);
\draw[use] (GH) -- (EM);
\draw[use] (AD.north east) -- (EM.south west);
\draw[use] (FC) -- (GH);
\draw[use] (TC.north east) -- (GH.south west);
\draw[use] (G1.east) -- (TC.west);
\draw[use] (FP.north east) -- (T2.south west);
\node[tool, text width=15.4cm] (S1) at (8.225,-7.78) {Infrared bound $\la\sigma_0\sigma_x\ra_{\beta_c}\le C|x|^{-(d-2)}$ (Lemma~\ref{lem:IR}): the only place where $d\ge3$ is used};
\draw[band] (3.95,-7.78 |- S1.north) -- (3.95,-7.05);
\draw[band] (12.35,-7.78 |- S1.north) -- (12.35,-7.05);
\node[sw, thmlook]  (g1) at (0.45,-8.60) {}; \node[lg] at (g1.east) {main result};
\node[sw, ourslook] (g2) at (3.35,-8.60) {}; \node[lg] at (g2.east) {our ingredient};
\node[sw, toollook, minimum width=0.8cm] (g3) at (6.50,-8.60) {}; \node[lg] at (g3.east) {existing result used in both columns};
\node[sw, knownlook] (g4) at (0.45,-9.10) {}; \node[lg] at (g4.east) {existing result};
\node[sw, redolook]  (g5) at (3.35,-9.10) {}; \node[lg] at (g5.east) {existing argument, adapted (the changes are described in Section~\ref{sec:ideas})};
\draw[use]  (0.20,-9.60) -- (0.70,-9.60) node[lg] {used in proof};
\draw[band] (3.10,-9.60) -- (3.90,-9.60) node[lg] {used in the column};
\end{tikzpicture}%
\end{NoHyper}
\caption{How Theorems~\ref{thm:A} and~\ref{thm:B} are proved. A solid arrow means that its source is
used in the proof of its target; only the main dependencies are drawn (Lemma~\ref{lem:complement}
is also used in Lemma~\ref{lem:far-rc}). Box styles give provenance; grey labels give the source of
each adapted step and where it is proved here.}
\label{fig:roadmap}
\end{figure}
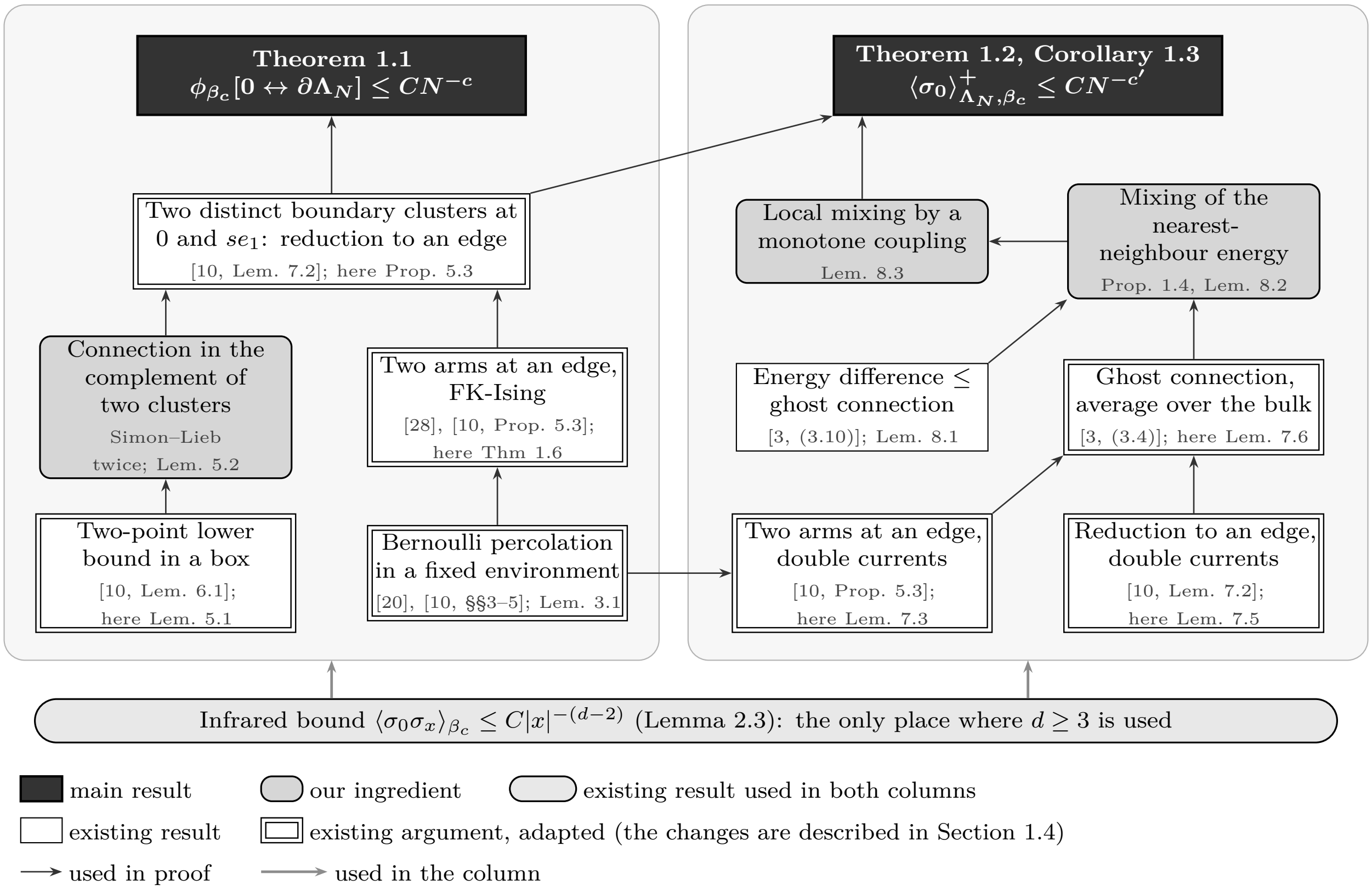

Figure~\ref{fig:roadmap} shows the structure. Write $\phi=\phi^0_{\beta_c}$ and
$\pi(N)=\phi[0\lr\partial\Lam_N]$, and fix a point $b=se_1$ with $1\le s\ll N$.

\paragraph{The FKG split.}
By the FKG inequality and translation invariance,
\[
\pi(N)^2\le\phi[0\lr\partial\Lam_N,\ b\lr b+\partial\Lam_N].
\]
On this event either $0$ and $b$ are connected, or they lie in two distinct clusters, both of which reach distance $N-s$ from the
origin. Hence
\begin{equation}\label{eq:split}
\pi(N)^2\le\phi[0\lr b]+\phi\bigl[\cF(s,N-s)\bigr],
\end{equation}
where $\cF(s,R)$ is the event that $0$ and $se_1$ lie in two distinct boundary clusters of $\Lam_R$.
This is the argument of~\cite[Lemma~10.1]{Cerf2015}, where the density $\theta(p)$ of the infinite
cluster of Bernoulli percolation stands in place of $\pi(N)$. The first term
of~\eqref{eq:split} is the two-point function $\la\sigma_0\sigma_b\ra_{\beta_c}$, which is at most
$Cs^{-(d-2)}$ by the infrared bound of Fr\"ohlich, Simon and Spencer~\cite{FSS}. The rest of the
proof bounds the second term, which is a quantitative statement of uniqueness.

\paragraph{Two arms at an edge.}
For Bernoulli site percolation, the analogue of Theorem~\ref{thm:twoarm} is Cerf's
\cite[Proposition~5.3]{Cerf2015}. Its proof has two parts. The first is a form of an identity of
Gandolfi, Grimmett and Russo: the expected number of closed edges of $\Lam_n$ whose endpoints lie in two
distinct boundary clusters equals $p^{-1}$ times the expectation of $\sum_C(p\,k(C)-o(C))$, where the
sum is over boundary clusters, $k(C)$ is the number of edges that touch $C$ and $o(C)$ the number of
those that are open. The second is a large-deviation estimate: when a cluster is explored, the
edges revealed are independent, so $|p\,k(C)-o(C)|$ is at most of order $\sqrt{k(C)\ln n}$ for all
clusters at once. There are at most $|\partial\Lam_n|$ boundary clusters and $\sum_Ck(C)$ is at most
twice the number of edges, so by the Cauchy--Schwarz inequality the expected number is at most of
order $n^{d-1/2}\sqrt{\ln n}$, out of about $dn^d$ edges.

Both parts use only that the edges being explored are independent. They use neither the symmetries
of the graph nor anything about the configuration elsewhere. We therefore prove them for a
Bernoulli percolation on part of an arbitrary finite graph, with the rest of the configuration
frozen and with an arbitrary set in the role of the boundary (Lemma~\ref{lem:ggr}). The
Edwards--Sokal coupling puts the FK-Ising model in this framework: given the spins, the open edges
form a Bernoulli percolation with parameter $p$ on the random graph of edges whose endpoints have
equal spins. Lemma~\ref{lem:ggr} applies for every spin configuration, with deterministic bounds,
and it controls the closed edges that have equal spins at their endpoints and separate two
boundary clusters. An edge that separates two boundary clusters has equal spins at its endpoints
with conditional probability at least $1/2$ given the FK configuration, so this restriction costs
a factor $2$. Translation invariance enters only at the very end, for the annealed measure.

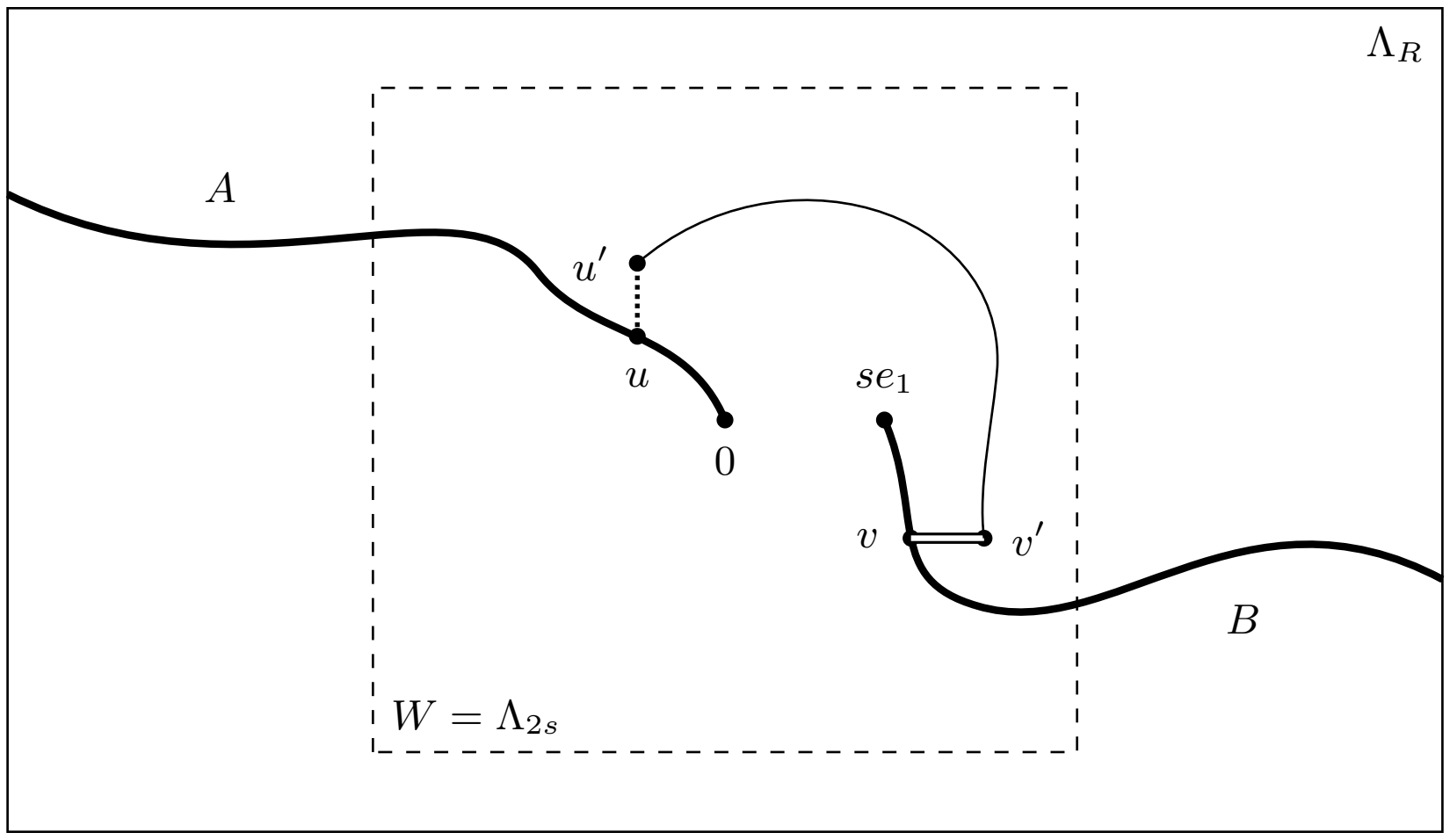
\begin{figure}[tp]
\centering
\begin{tikzpicture}[x=1cm,y=1cm,font=\footnotesize,line width=0.5pt]
\draw (-5.4,-3.1) rectangle (5.4,3.1);
\node[anchor=north east] at (5.4,3.1) {$\Lam_R$};
\draw[dashed] (-2.65,-2.5) rectangle (2.65,2.5);
\node[anchor=south west] at (-2.65,-2.5) {$W=\Lam_{2s}$};
\draw[line width=1.6pt] (0,0) .. controls (-0.3,0.7) and (-1.0,0.6) .. (-1.4,1.1)
  .. controls (-2.0,1.9) and (-3.6,0.8) .. (-5.4,1.7);
\draw[line width=1.6pt] (1.2,0) .. controls (1.5,-0.7) and (1.2,-1.2) .. (1.9,-1.4)
  .. controls (2.9,-1.7) and (3.9,-0.4) .. (5.4,-1.2);
\fill (0,0) circle (1.8pt) node[below=2pt] {$0$};
\fill (1.2,0) circle (1.8pt) node[above=2pt] {$se_1$};
\node at (-3.8,1.75) {$A$};
\node at (3.9,-1.5) {$B$};
\fill (-0.66,0.63) circle (1.8pt) node[below=3pt] {$u$};
\fill (-0.66,1.18) circle (1.8pt) node[left=2pt] {$u'$};
\draw[densely dotted, line width=1pt] (-0.66,0.63) -- (-0.66,1.18);
\fill (1.40,-0.89) circle (1.8pt) node[left=3pt] {$v$};
\fill (1.95,-0.89) circle (1.8pt) node[right=2pt] {$v'$};
\draw[double, double distance=1.2pt, line width=0.6pt] (1.40,-0.89) -- (1.95,-0.89);
\draw (-0.66,1.18) .. controls (0.4,2.1) and (2.1,1.6) .. (2.05,0.4)
  .. controls (2.02,0.0) and (1.9,-0.5) .. (1.95,-0.89);
\end{tikzpicture}
\caption{The reduction of Proposition~\ref{prop:far}. The clusters $A$ and $B$ of $0$ and $se_1$ in
$\Lam_R$ are distinct and reach $\partial\Lam_R$. Lemma~\ref{lem:complement} gives a neighbour $u'$ of
$A$ and a neighbour $v'$ of $B$, both in $W$, which are connected inside $W\setminus(A\cup B)$ with
probability at least $\rho_s$ (thin curve). Opening the edge $\{v',v\}$ (double line) attaches the
cluster of $u'$ to $B$. The closed edge $\{u,u'\}$ (dotted) then has its endpoints in two distinct
boundary clusters of $\Lam_R$.}
\label{fig:far}
\end{figure}

\paragraph{From a far pair to an edge.}
To bound $\phi[\cF(s,R)]$ we follow~\cite[Lemma~7.2]{Cerf2015}. Let $A$ and $B$ be the clusters of
$0$ and $b$ in $\Lam_R$, and suppose that they are distinct boundary clusters. If a neighbour $u'$
of $A$ and a neighbour $v'$ of $B$ are connected in the complement of $A\cup B$ inside the box
$W=\Lam_{2s}$, then opening one edge between $v'$ and $B$ merges the cluster of $u'$ with $B$, and
the closed edge between $A$ and $u'$ then separates two boundary clusters of $\Lam_R$: we are in
the situation of Theorem~\ref{thm:twoarm}, at an edge of $W$ (Figure~\ref{fig:far}). For Bernoulli
percolation the complement of $A\cup B$ is independent of the two clusters, and a connection as
above exists with probability at least that of $\{0\lr b\text{ in }W\}$. For the FK-Ising model,
the domain Markov property says that the configuration in the complement is an FK-Ising measure
with some boundary condition, which dominates the \emph{free} measure of the complement. Free
boundary conditions along $A$ and $B$ make the complement less connected than the unconditioned
measure, and one needs a reason why a polynomial amount of connectivity survives. The reason is the
Simon--Lieb inequality~\cite{Simon1980,Lieb1980}. Applied twice, first cutting along $A$ and then
along $B$, it shows that for some neighbours $u'$ of $A$ and $v'$ of $B$,
\[
\la\sigma_{u'}\sigma_{v'}\ra_{W\setminus(A\cup B),\beta_c}\ \ge\ \frac{\la\sigma_0\sigma_b\ra_{W,\beta_c}}{(2d\beta_c|W|)^2}
\]
(Lemma~\ref{lem:complement}). The right-hand side is at least a negative power of $s$, because at
$\beta_c$ the two-point function inside a box is bounded below polynomially
(Lemma~\ref{lem:lower}); this follows, as in~\cite[Lemma~6.1]{Cerf2015}, from an inequality of
Duminil-Copin and Tassion~\cite{DCT} (Lemma~\ref{lem:DCT}), with Griffiths' inequality in place of
the Harris inequality. The outcome is
$\phi[\cF(s,R)]\le Cs^{6d-2}\sqrt{\ln R/R}$ (Proposition~\ref{prop:far}), and~\eqref{eq:split} with
$s=N^{1/(2(7d-4))}$ gives Theorem~\ref{thm:A}.

\paragraph{The plus boundary condition.}
The FKG split works equally well under $\phi^1_{\Lam_N,\beta_c}$, and both terms
of~\eqref{eq:split} then concern the configuration in a box $W=\Lam_r$ with $r$ a small power of
$N$. Theorem~\ref{thm:B} follows from the estimates above once we know that $\phi^1_{\Lam_N,\beta_c}$
and $\phi^0_{\beta_c}$ are close on $E(W)$. Under a monotone coupling, the two configurations differ
at a given edge with probability equal to the difference of the edge densities, so it suffices to
prove Proposition~\ref{prop:D}, that is, to bound
$\la\sigma_x\sigma_y\ra^+_{\Lam}-\la\sigma_x\sigma_y\ra_{\Lam}$ for neighbours $x,y$ in the bulk.

Aizenman, Duminil-Copin and Sidoravicius~\cite{ADCS} bounded this difference by a constant times
the probability that $x$ is connected to the boundary (the ``ghost'') in the sum of two
independent sourceless random currents, one with free and one with plus boundary
condition~\cite[(3.10)]{ADCS}. They then showed that this probability tends to $0$, by a
Cauchy--Schwarz argument that rests on the uniqueness of the infinite cluster of the double
current~\cite[(3.4)]{ADCS}. We make this step quantitative. For a block of $r$ collinear sites,
the square of the expected number of sites connected to the ghost is at most the sum, over pairs
$x,y$ of the block, of the probability that $x$ and $y$ are in the same cluster, plus the
probability that they are in two distinct clusters both connected to the ghost. The first
probability is $\la\sigma_x\sigma_y\ra_{\Lam}\la\sigma_x\sigma_y\ra^+_{\Lam}$ by the switching lemma, hence
at most $C|x-y|^{-(d-2)}$ by the infrared bound. For the second we repeat the two steps above for
double currents. Conditionally on the parities of the two currents, the edges at which both
parities are even are open independently with probability $\tanh^2\beta$, and the other edges are
open (Lemma~\ref{lem:parity}); so Lemma~\ref{lem:ggr} applies and gives a two-arm bound at an edge
(Lemma~\ref{lem:twoarm-rc}). In the reduction from far pairs to edges, the domain Markov property
is replaced by a Markov property of the clusters of the double current (Lemma~\ref{lem:markov}),
and the lower bound for connections in the complement comes from the switching lemma, which
expresses the connection probability in the complement $G$ of the two clusters as a product of two two-point
functions on $G$, each at least $\la\sigma_{u'}\sigma_{v'}\ra_{G,\beta_c}$
(Lemma~\ref{lem:far-rc}).

The double-current measure in a box is not translation invariant, so the two-arm bound, which is a
bound on a sum over the edges of a box, yields only averages over the bulk
(Lemma~\ref{lem:bulk}). Monotonicity in the domain converts the average into a bound at a fixed
edge: the difference $\la\sigma_x\sigma_y\ra^+_\Lam-\la\sigma_x\sigma_y\ra_\Lam$ decreases when $\Lam$
grows, so its value at the central edge of $\Lam_{2L}$ is at most its value at any edge in the bulk
of $\Lam_L$ (Lemma~\ref{lem:energy}).

\subsection{Exponents, and the role of the dimension}\label{sec:exponents}

The exponents in Theorems~\ref{thm:A} and~\ref{thm:B} are explicit, very small, and not optimized.
In Theorem~\ref{thm:A} the losses are the square in the FKG split and the factor $s^{6d-2}$ in the
reduction to an edge. In Theorem~\ref{thm:B} three more are compounded: the cost $j^{9d-4}$ of the
reduction for double currents, the Cauchy--Schwarz step, and the union bound over the edges of
$W$ in the monotone coupling. We chose the scales for convenience and did not try to balance them
optimally.

The dimension enters only through the infrared bound, which is used in three places: the first
term of~\eqref{eq:split}, in both theorems; the same-cluster term of the double current; and the
sum $\sum_{x\in\Lam_n}\la\sigma_0\sigma_x\ra_{\beta_c}\le Cn^2$ in the proof of Corollary~\ref{cor:C}.
Theorem~\ref{thm:twoarm}, Lemma~\ref{lem:lower} and Proposition~\ref{prop:far} hold for every
$d\ge2$, and the proof of Theorem~\ref{thm:A} shows that, in any dimension $d\ge2$, a bound
$\la\sigma_0\sigma_{se_1}\ra_{\beta_c}\le Cs^{-a}$ with $a>0$ implies
$\phi^0_{\beta_c}[0\lr\partial\Lam_N]\le C'N^{-c}$ for every $c<a/(4(6d-2+a))$. As a check, consider
$d=2$, where there is no infrared bound but the critical two-point function decays like
$s^{-1/4}$ along an axis~\cite{Wu1966,McCoyWu}: the proof gives every exponent $c<1/164$, which is
consistent with, and much weaker than, the true value $1/8$.

\subsection{Organization}

Section~\ref{sec:setting} fixes the notation and lists the classical inputs.
Section~\ref{sec:ggr} proves the bound for Bernoulli percolation in a fixed environment, and
Section~\ref{sec:twoarm} deduces Theorem~\ref{thm:twoarm}. Section~\ref{sec:far} contains the
reduction from a far pair to an edge, and Section~\ref{sec:proofA} the proof of
Theorem~\ref{thm:A}. Section~\ref{sec:currents} repeats the two steps for double random currents.
Section~\ref{sec:proofB} proves Proposition~\ref{prop:D} and Theorem~\ref{thm:B}, and
Section~\ref{sec:proofC} proves Corollary~\ref{cor:C}. Section~\ref{sec:remarks} records the
statement for Bernoulli percolation, comments on other random-cluster models, and lists what the
method does not give.

\section{Setting and classical inputs}\label{sec:setting}

Throughout, $d\ge2$ unless a statement says otherwise, and $C$, $c$ denote positive finite
constants that depend only on $d$ and may change from line to line. A finite set $S\subset\Z^d$ is
identified with the graph $(S,E(S))$ that it induces, and $x+\Lam_n$ is the box of radius $n$ centred
at $x$.

\subsection{Boundary clusters}\label{sec:clusters}

Recall from Section~\ref{sec:main} the clusters of a configuration in a finite set $Q$ and the
boundary clusters of $Q$. For an edge $f=\{u,v\}\in E(Q)$ let
\[
\cT_f(Q)=\{u\text{ and }v\text{ lie in two distinct boundary clusters of }Q\},
\]
so that $\cA^{(i)}_2(m)=\cT_{\{0,e_i\}}(\Lam_m)$. On $\cT_f(Q)$ the edge $f$ is closed. We shall use
several times the following monotonicity in the box. Let $Q'\subset Q$ be finite sets and let
$u,v\in Q'$. Then
\begin{multline}\label{eq:shrink}
\{u,v\text{ lie in two distinct boundary clusters of }Q\}\\
\subset\{u,v\text{ lie in two distinct boundary clusters of }Q'\}.
\end{multline}
Indeed, vertices in distinct clusters in $Q$ are in distinct clusters in $Q'$. And if $u\in Q'$ lies
in a boundary cluster of $Q$, take an open path in $Q$ from $u$ to $\partial Q$: either it leaves $Q'$,
and its last vertex before leaving is in $\partial Q'$, or it stays in $Q'$ and ends in
$\partial Q\cap Q'\subset\partial Q'$. In particular $\cA^{(i)}_2(m')\subset\cA^{(i)}_2(m)$ for $m'\ge m$.

\subsection{The Ising model}\label{sec:ising}

For a finite subgraph $G=(V,E)$ of $\Z^d$, $\beta\ge0$ and a field $h\in[0,\infty)^V$, let
$\la\cdot\ra_{G,\beta,h}$ be the Ising measure on $\{\pm1\}^V$ with weights
$\exp(\beta\sum_{xy\in E}\sigma_x\sigma_y+\sum_{x\in V}h_x\sigma_x)$, and
$\la\cdot\ra_{G,\beta}=\la\cdot\ra_{G,\beta,0}$. For a finite set $\Lam$, the measure
$\la\cdot\ra^+_{\Lam,\beta}$ of Section~\ref{sec:problem} is $\la\cdot\ra_{\Lam,\beta,h}$ with
$h_x=\beta\,\#\{y\notin\Lam:y\sim x\}$. We write $\sigma_A=\prod_{x\in A}\sigma_x$ and
$\la\sigma_x;\sigma_y\ra=\la\sigma_x\sigma_y\ra-\la\sigma_x\ra\la\sigma_y\ra$.

\begin{lemma}[Griffiths' inequalities~\cite{Griffiths1967,KellySherman}]\label{lem:griffiths}
Let $G=(V,E)\subset H=(V',E')$ be finite subgraphs of $\Z^d$, let $h\in[0,\infty)^V$ and
$h'\in[0,\infty)^{V'}$ with $h_x\le h'_x$ for $x\in V$, and let $A,B\subset V$. Then:
\begin{enumerate}
\item[\textup{(i)}] $\la\sigma_A\sigma_B\ra_{G,\beta,h}\ge\la\sigma_A\ra_{G,\beta,h}\la\sigma_B\ra_{G,\beta,h}$;
\item[\textup{(ii)}] $\la\sigma_A\ra_{G,\beta,h}\le\la\sigma_A\ra_{H,\beta,h'}$;
\item[\textup{(iii)}] for finite sets $\Lam\subset\Lam'\subset\Z^d$ and $A\subset\Lam$,
$\la\sigma_A\ra^+_{\Lam',\beta}\le\la\sigma_A\ra^+_{\Lam,\beta}$.
\end{enumerate}
\end{lemma}

Items (i) and (ii) are~\cite[Propositions~2.2 and~2.3]{vEGPS}. Item (iii) follows from (ii): adding
a field $t\ge0$ at the vertices of $\Lam'\setminus\Lam$ to the measure $\la\cdot\ra^+_{\Lam',\beta}$ does
not decrease $\la\sigma_A\ra$, and as $t\to\infty$ the measure converges to $\la\cdot\ra^+_{\Lam,\beta}$;
see also~\cite[Chapter~3]{FV}, and~\cite[(2.3)]{vEGPS} for one-point functions. By (ii),
$\la\sigma_x\sigma_y\ra_{G,\beta}\le\la\sigma_x\sigma_y\ra_\beta$ for every finite $G$, and
$\la\sigma_x\sigma_y\ra_{G,\beta}\ge\tanh\beta$ whenever $xy$ is an edge of $G$, the right-hand side being
the correlation on the graph that consists of this edge alone.

\begin{lemma}[Simon--Lieb inequality~\cite{Simon1980,Lieb1980}]\label{lem:SL}
Let $G\subset\Z^d$ be a finite set, $S\subset G$, $x\in S$ and $y\in G\setminus S$. Then for every
$\beta\ge0$,
\[
\la\sigma_x\sigma_y\ra_{G,\beta}\le\beta\sum_{\substack{u\in S,\ v\in G\setminus S\\ u\sim v}}
\la\sigma_x\sigma_u\ra_{S,\beta}\,\la\sigma_v\sigma_y\ra_{G,\beta}.
\]
\end{lemma}

In this form, with the correlation inside $S$ on the right and a factor $\beta$ for each edge
leaving $S$, the inequality is~\cite[Proposition~2.13]{vEGPS} for a set $B$ reduced to the point $y$,
translated so that $x$ is the origin and rewritten with~\eqref{eq:es-intro}; see also the proof
of~\cite[Lemma~2.7]{DCT}.

\begin{lemma}[Infrared bound~\cite{FSS,MMS}]\label{lem:IR}
Let $d\ge3$. There is a constant $C_{\mathrm{IR}}<\infty$ such that
$\la\sigma_0\sigma_x\ra_{\beta_c}\le C_{\mathrm{IR}}\,(1\vee|x|)^{-(d-2)}$ for every $x\in\Z^d$.
\end{lemma}

This is~\cite[(2.25)]{vEGPS}; it combines the infrared bound of Fr\"ohlich, Simon and
Spencer~\cite{FSS} with the inequalities of Messager and Miracle-Sol\'e~\cite{MMS}, and a detailed
proof is given in~\cite[Section~3]{Panis2023}.

\begin{lemma}[Duminil-Copin and Tassion~\cite{DCT}]\label{lem:DCT}
For every finite set $S\subset\Z^d$ containing $0$,
\[
\tanh(\beta_c)\sum_{x\in S}\ \sum_{y\notin S,\ y\sim x}\la\sigma_0\sigma_x\ra_{S,\beta_c}\ge1 .
\]
\end{lemma}

This is item~4 of~\cite[Section~2.2]{DCT}, a consequence of the characterization of $\beta_c$ proved
there.

\subsection{The FK-Ising model}\label{sec:fk}

Recall the measures $\phi^\xi_{G,\beta}$ of~\eqref{eq:fk}, and set $p=1-e^{-2\beta}$, so that
$e^{2\beta}-1=p/(1-p)$.

\begin{lemma}[Edwards--Sokal coupling~\cite{ES}]\label{lem:ES}
Let $\beta>0$ and $p=1-e^{-2\beta}$.
\begin{enumerate}
\item[\textup{(i)}] Let $G=(V,E)$ be a finite subgraph of $\Z^d$. There is a coupling $(\sigma,\omega)$
of $\la\cdot\ra_{G,\beta}$ and $\phi^0_{G,\beta}$ with the following two properties. Given $\sigma$, the
variables $(\omega_e)_{e\in E}$ are independent, $\omega_e=0$ if the endpoints of $e$ have different
spins, and $\omega_e=1$ with probability $p$ otherwise. Given $\omega$, the spin is constant on each
cluster of $\omega$, and the spins of the clusters are independent and uniform on $\{\pm1\}$.
Consequently $\phi^0_{G,\beta}[x\lr y]=\la\sigma_x\sigma_y\ra_{G,\beta}$ for $x,y\in V$, and
$\phi^0_{G,\beta}[\omega_e=1]=\tfrac p2(1+\la\sigma_x\sigma_y\ra_{G,\beta})$ for $e=\{x,y\}\in E$.
\item[\textup{(ii)}] Let $\Lam$ be a box $z+\Lam_N$ with $N\ge1$, and
$\Lam^\circ=\Lam\setminus\partial\Lam=z+\Lam_{N-1}$. The same statement holds for $\phi^1_{\Lam,\beta}$
and the Ising measure on $\Lam$ conditioned on $\sigma\equiv+1$ on $\partial\Lam$, which on $\Lam^\circ$ is
$\la\cdot\ra^+_{\Lam^\circ,\beta}$; here all the vertices of $\partial\Lam$ count as one cluster, whose spin
is $+1$. Consequently, for $x\in\Lam^\circ$ and $e=\{x,y\}\in E(\Lam^\circ)$,
\[
\phi^1_{\Lam,\beta}[x\lr\partial\Lam]=\la\sigma_x\ra^+_{\Lam^\circ,\beta},\qquad
\phi^1_{\Lam,\beta}[\omega_e=1]=\tfrac p2\bigl(1+\la\sigma_x\sigma_y\ra^+_{\Lam^\circ,\beta}\bigr).
\]
\end{enumerate}
\end{lemma}

Part (i) is~\cite[Theorems~1.10 and~1.13]{GrimmettRCM}; see also~\cite[Proposition~1.2]{DCLectures}.
For part (ii), note that under the wired boundary condition every vertex of $\partial\Lam$ is joined
to the outside of $\Lam$, which is connected; so $k^1(\omega)$ is the number of clusters of the graph
obtained from $(\Lam,\omega)$ by identifying the vertices of $\partial\Lam$, and (i) applies to this
graph, with the spin of the identified vertex fixed to $+1$. The spin marginal is the Ising measure
on $\Lam$ with $\sigma\equiv+1$ on $\partial\Lam$. A spin of $\Lam^\circ$ has all its neighbours in $\Lam$,
and those outside $\Lam^\circ$ are in $\partial\Lam$, so this is $\la\cdot\ra^+_{\Lam^\circ,\beta}$.

\begin{lemma}[Properties of the FK-Ising model]\label{lem:fk}
Let $G=(V,E)$ be a finite subgraph of $\Z^d$, $\xi$ a boundary condition and $\beta>0$.
\begin{enumerate}
\item[\textup{(i)}] \emph{FKG inequality.} $\phi^\xi_{G,\beta}[\cE\cap\cE']\ge\phi^\xi_{G,\beta}[\cE]\,
\phi^\xi_{G,\beta}[\cE']$ for increasing events $\cE,\cE'$, and the same holds for $\phi^0_\beta$.
\item[\textup{(ii)}] \emph{Domain Markov property.} Let $H=(V',E')\supset G$ be a finite subgraph. Under
$\phi^\xi_{H,\beta}$, conditionally on the states of the edges of $E'\setminus E$, the law of
$(\omega_e)_{e\in E}$ is $\phi^{\xi'}_{G,\beta}$, where $\xi'$ is given by these states on $E'\setminus E$ and
by $\xi$ elsewhere.
\item[\textup{(iii)}] \emph{Comparison of boundary conditions.}
$\phi^0_{G,\beta}\stle\phi^\xi_{G,\beta}\stle\phi^1_{G,\beta}$.
\item[\textup{(iv)}] \emph{Infinite volume.} The limit $\phi^0_\beta$ of $\phi^0_{\Lam_M,\beta}$ as
$M\to\infty$ exists and is invariant under translations. For every finite set $\Lam$,
$\phi^0_{\Lam,\beta}\stle\phi^0_\beta|_{E(\Lam)}\stle\phi^1_{\Lam,\beta}$.
\item[\textup{(v)}] \emph{Finite energy.} If $\omega_e=0$ and $\omega^e$ is the configuration obtained
from $\omega$ by opening $e$, then $\phi^\xi_{G,\beta}[\omega]\le\frac{2(1-p)}{p}\,\phi^\xi_{G,\beta}[\omega^e]$.
\end{enumerate}
\end{lemma}

Here $\stle$ is stochastic domination. Items (i)--(iii) are~\cite[Lemmas~4.13 and~4.14]{GrimmettRCM}
and~\cite[Theorem~4.17]{GrimmettRCM}; see also~\cite[Propositions~2.11 and~2.12]{vEGPS}. The first
part of (iv) is~\cite[Theorem~4.19]{GrimmettRCM}, and the second follows from (ii) and (iii) applied
in $\Lam_M\supset\Lam$, letting $M\to\infty$. Item (v) is read off~\eqref{eq:fk}: opening an edge
multiplies the product by $p/(1-p)$ and changes the number of components by $0$ or $-1$.

\section{Bernoulli percolation in a fixed environment}\label{sec:ggr}

This section contains the only large-deviation estimate of the paper. It is the argument of
Gandolfi, Grimmett and Russo~\cite{GGR}, after Aizenman, Kesten and Newman~\cite{AKN}, in the
quantitative form of Cerf~\cite[Sections~3--5]{Cerf2015}, written for bond percolation on part of an
arbitrary finite graph.

Let $\Gamma=(V,E)$ be a finite graph, $E_0\subset E$ a set of edges,
$\eta\in\{0,1\}^{E\setminus E_0}$ a configuration on the other edges, $\partial\subset V$ a set of
vertices, and $p\in(0,1)$. Let $\omega\in\{0,1\}^E$ be the random configuration that equals $\eta$ on
$E\setminus E_0$ and whose values on $E_0$ are independent Bernoulli variables of parameter $p$.
Clusters are the connected components of $(V,\{e:\omega_e=1\})$, and a \emph{$\partial$-cluster} is a
cluster that meets $\partial$. For a cluster $C$ let
\begin{gather*}
k(C)=\#\{e\in E_0:e\text{ has an endpoint in }C\},\qquad
o(C)=\#\{e\in E_0:\omega_e=1,\ e\subset C\},\\
\Delta(C)=p\,k(C)-o(C).
\end{gather*}
Let $\cH$ be the set of edges $e\in E_0$ with $\omega_e=0$ whose two endpoints lie in two distinct
$\partial$-clusters. Let $V_0$ be the set of endpoints of the edges of $E_0$, and let $N_{\max}$ be a
deterministic upper bound for the number of $\partial$-clusters $C$ with $k(C)\ge1$.

\begin{lemma}\label{lem:ggr}
In this setting:
\begin{enumerate}
\item[\textup{(i)}] $\displaystyle\E|\cH|=\frac1p\,\E\Bigl[\sum_{C}\Delta(C)\Bigr]$, where the sum is over
the $\partial$-clusters;
\item[\textup{(ii)}] for every $t>0$,
$\displaystyle\E|\cH|\le\frac1p\Bigl[t\sqrt{2|E_0|N_{\max}}+4|V_0||E_0|^2e^{-2t^2}\Bigr]$.
\end{enumerate}
\end{lemma}

\begin{proof}
(i) For $e\in E_0$ let $\mathrm{Att}_e$ be the event that some endpoint of $e$ is joined to $\partial$ by
an open path that does not use $e$; a path of length $0$ counts, so $\mathrm{Att}_e$ holds as soon as
an endpoint of $e$ is in $\partial$. This event is measurable with respect to $(\omega_f)_{f\ne e}$,
hence independent of $\omega_e$. All sums over $C$ below are over $\partial$-clusters.

If $\omega_e=1$, then $e$ lies in a $\partial$-cluster if and only if $\mathrm{Att}_e$ holds. One
direction is clear. For the other, let $e=uv$ lie in a cluster containing $w\in\partial$ and take a
self-avoiding open path from $u$ to $w$; if it uses $e$, then $e$ is its first edge and the rest of
the path joins $v$ to $w$ without using $e$. Hence
$\sum_Co(C)=\#\{e\in E_0:\omega_e=1,\ \mathrm{Att}_e\}$.

If $\omega_e=0$, the number of $\partial$-clusters that contain an endpoint of $e$ is $0$, $1$ or $2$; it
is at least $1$ if and only if $\mathrm{Att}_e$ holds, and it equals $2$ if and only if $e\in\cH$.
Hence $\sum_C\bigl(k(C)-o(C)\bigr)=\#\{e\in E_0:\omega_e=0,\ \mathrm{Att}_e\}+|\cH|$.

Taking expectations and using the independence of $\omega_e$ and $\mathrm{Att}_e$, with
$a=\sum_{e\in E_0}\Pp(\mathrm{Att}_e)$, we get $\E\sum_Co(C)=pa$ and
$\E\sum_C(k(C)-o(C))=(1-p)a+\E|\cH|$. Eliminating $a$,
\[
\E|\cH|=\E\sum_C\Bigl[k(C)-o(C)-\frac{1-p}{p}\,o(C)\Bigr]=\frac1p\,\E\sum_C\bigl(p\,k(C)-o(C)\bigr).
\]

(ii) Fix $x\in V_0$ and explore its cluster $C(x)$ as follows. The edges of $E\setminus E_0$ are known.
Repeatedly reveal the state of an unrevealed edge of $E_0$ that has an endpoint in the current
component of $x$, and update the component, until no such edge is left. The choice of the next edge
depends only on $\eta$ and on the states already revealed, so the successive revealed states
$Y_1,Y_2,\dots$, continued by independent coins after the exploration stops, are independent
Bernoulli variables of parameter $p$. When the exploration stops, the edges revealed are exactly
the $k(C(x))$ edges of $E_0$ that touch $C(x)$, and $o(C(x))$ is the number of them that are open.
So for every $k\ge1$, by Hoeffding's inequality~\cite{Hoeffding},
\[
\Pp\bigl(k(C(x))=k,\ |\Delta(C(x))|\ge t\sqrt k\bigr)\le
\Pp\bigl(|Y_1+\dots+Y_k-pk|\ge t\sqrt k\bigr)\le2e^{-2t^2}.
\]
Let $\cG$ be the event that $|\Delta(C(x))|<t\sqrt{k(C(x))}$ for all $x\in V_0$ with $k(C(x))\ge1$. A
union bound over $x\in V_0$ and $1\le k\le|E_0|$ gives $\Pp(\cG^c)\le2|V_0||E_0|e^{-2t^2}$. Every
cluster with $k(C)\ge1$ contains a vertex of $V_0$, and $\sum_Ck(C)\le2|E_0|$ because an edge touches
at most two clusters. On $\cG$, by the Cauchy--Schwarz inequality,
\[
\sum_C|\Delta(C)|\le t\sum_C\sqrt{k(C)}\le t\sqrt{N_{\max}\cdot2|E_0|},
\]
the sums being over the $\partial$-clusters with $k(C)\ge1$. In all cases
$\sum_C|\Delta(C)|\le\sum_Ck(C)\le2|E_0|$. Inserting these two bounds into (i) gives (ii).
\end{proof}

\begin{remark}\label{rem:ggr}
Compared with~\cite[Sections~3--5]{Cerf2015}, Lemma~\ref{lem:ggr} is for bonds instead of sites, the
graph is arbitrary, part of the configuration is frozen, and the set $\partial$ is arbitrary. No
symmetry of $\Gamma$ is used, and the bound (ii) depends on the environment $(\Gamma,E_0,\eta,\partial)$
only through $|E_0|$, $|V_0|$ and $N_{\max}$. This is what allows us to apply it conditionally on a
random environment.
\end{remark}

\section{Two arms at an edge: proof of Theorem~\ref{thm:twoarm}}\label{sec:twoarm}

Fix $n\ge1$ and $M\ge3n$, and let $(\sigma,\omega)$ be the Edwards--Sokal pair of
Lemma~\ref{lem:ES}(i) on $\Lam_M$. Let $G_\sigma$ be the set of edges of $E(\Lam_M)$ whose endpoints
have equal spins. Given $\sigma$, the configuration $\omega$ vanishes outside $G_\sigma$, and its
values on $G_\sigma$ are independent Bernoulli variables of parameter $p$. Conditionally on
$\sigma$, we apply Lemma~\ref{lem:ggr} to
\[
\Gamma=\bigl(\Lam_n,\ G_\sigma\cap E(\Lam_n)\bigr),\qquad E_0=G_\sigma\cap E(\Lam_n),\qquad
\partial=\partial\Lam_n .
\]
The clusters of $\Gamma$ are the clusters of $\omega$ in $\Lam_n$, and the $\partial$-clusters are the
boundary clusters of $\Lam_n$. Distinct boundary clusters contain distinct vertices of
$\partial\Lam_n$, so we may take $N_{\max}=|\partial\Lam_n|\le{2d(2n+1)^{d-1}}$; moreover
$|E_0|\le d(2n+1)^d$ and $|V_0|\le(2n+1)^d$. Choose $t$ by $2t^2=3d\ln(2n+1)+\ln(4d^2)$. Then the
second term in Lemma~\ref{lem:ggr}(ii) is at most $1$, and for every $\sigma$,
\begin{equation}\label{eq:Hsigma}
\E\bigl[\,|\cH_\sigma|\;\big|\;\sigma\bigr]\le\frac1p\Bigl[2dt\,(2n+1)^{d-1/2}+1\Bigr],
\end{equation}
where $\cH_\sigma$ is the set of edges $e\in E(\Lam_n)$ with equal spins at their endpoints,
$\omega_e=0$, and endpoints in two distinct boundary clusters of $\Lam_n$. In other words,
$\cH_\sigma$ is the set of edges $e\in E(\Lam_n)$ for which $\cT_e(\Lam_n)$ occurs and the endpoints of
$e$ have equal spins.

We now remove the condition on the spins. Given $\omega$, on the event $\cT_e(\Lam_n)$ the endpoints
of $e$ have equal spins with conditional probability $1/2$ if they lie in different clusters of
$\omega$ in $\Lam_M$, and with probability $1$ otherwise. Hence
$\Pp(e\in\cH_\sigma)\ge\frac12\phi^0_{\Lam_M,\beta}[\cT_e(\Lam_n)]$, and by~\eqref{eq:Hsigma},
\[
\sum_{e\in E(\Lam_n)}\phi^0_{\Lam_M,\beta}\bigl[\cT_e(\Lam_n)\bigr]\le\frac2p\Bigl[2dt\,(2n+1)^{d-1/2}+1\Bigr].
\]
The events $\cT_e(\Lam_n)$ depend on finitely many edges, so the same bound holds for $\phi^0_\beta$,
by letting $M\to\infty$.

Finally we use translation invariance. Let $e=\{x,x+e_i\}\in E(\Lam_n)$. Since
$x+\Lam_{2n}\supset\Lam_n$, the inclusion~\eqref{eq:shrink} shows that $\cT_e(x+\Lam_{2n})$, which is
the translate by $x$ of $\cA^{(i)}_2(2n)$, is contained in $\cT_e(\Lam_n)$. There are
$2n(2n+1)^{d-1}$ edges of direction $i$ in $E(\Lam_n)$, and $\phi^0_\beta$ is invariant under
translations (Lemma~\ref{lem:fk}(iv)), so
\[
\phi^0_\beta\bigl[\cA^{(i)}_2(2n)\bigr]\le\frac{2\bigl[2dt\,(2n+1)^{d-1/2}+1\bigr]}{p\cdot2n(2n+1)^{d-1}}
\le\kappa'\sqrt{\frac{\ln n}{n}}\qquad(n\ge2),
\]
with $\kappa'=C/p$. For $m\ge4$ we apply this with $n=\lfloor m/2\rfloor$ and use
$\cA^{(i)}_2(m)\subset\cA^{(i)}_2(2n)$; for $m\in\{2,3\}$ the bound holds if $\kappa$ is large enough.
This proves Theorem~\ref{thm:twoarm}. \qed

\begin{remark}\label{rem:potts}
The proof uses the Ising structure only through the Edwards--Sokal coupling. The same argument
therefore applies to the random-cluster model with an integer cluster weight $q\ge2$, through its
coupling with the Potts model, with the factor $2$ replaced by $q$; for real $q\ge1$ one can use
instead the colouring representation recalled in~\cite[\S3.3]{Hutchcroft2020}, which goes back
to~\cite{BGJ}, at the cost of a factor $q^2$. We do not need these extensions and do not write them
out.
\end{remark}

\section{From a far pair to an edge}\label{sec:far}

In this section $\beta=\beta_c$ and $p=1-e^{-2\beta_c}$. We first bound the two-point function in a box
from below, then prove the lower bound for connections in the complement of two clusters, and
finally carry out the reduction.

\begin{lemma}[Two-point lower bound in a box]\label{lem:lower}
Let $d\ge2$. There is $c_3=c_3(d)>0$ such that for every $j\ge1$ and every finite subgraph $G$ of
$\Z^d$ that contains the graphs induced by $\Lam_{\lceil j/2\rceil}$ and by
$je_1+\Lam_{\lceil j/2\rceil}$,
\[
\la\sigma_0\sigma_{je_1}\ra_{G,\beta_c}\ge c_3\,j^{-2(d-1)}.
\]
\end{lemma}

\begin{proof}
Let first $j=2m$ with $m\ge1$. By Lemma~\ref{lem:DCT} with $S=\Lam_m$, and since each vertex of
$\partial\Lam_m$ has at most $d$ neighbours outside $\Lam_m$, there is $x^*\in\partial\Lam_m$ with
$\la\sigma_0\sigma_{x^*}\ra_{\Lam_m,\beta_c}\ge1/(d|\partial\Lam_m|)$. The measure
$\la\cdot\ra_{\Lam_m,\beta_c}$ is invariant under permutations and sign changes of the coordinates,
which fix $0$ and preserve $\Lam_m$, so we may assume that $x^*_1=m$. The reflection
$x\mapsto(2m-x_1,x_2,\dots,x_d)$ fixes $x^*$, maps $0$ to $2me_1$ and maps $\Lam_m$ onto
$2me_1+\Lam_m$. By Lemma~\ref{lem:griffiths}(i) and (ii),
\[
\la\sigma_0\sigma_{2me_1}\ra_G\ge\la\sigma_0\sigma_{x^*}\ra_G\la\sigma_{x^*}\sigma_{2me_1}\ra_G
\ge\la\sigma_0\sigma_{x^*}\ra_{\Lam_m}\la\sigma_{x^*}\sigma_{2me_1}\ra_{2me_1+\Lam_m}
=\la\sigma_0\sigma_{x^*}\ra_{\Lam_m}^2\ge\frac{1}{(d|\partial\Lam_m|)^2},
\]
all correlations being at $\beta_c$. Let now $j=2m+1$ with $m\ge0$. The graph $G$ contains
$\Lam_m$, $2me_1+\Lam_m$ and the edge $\{2me_1,je_1\}$, so
$\la\sigma_0\sigma_{je_1}\ra_G\ge\la\sigma_0\sigma_{2me_1}\ra_G\la\sigma_{2me_1}\sigma_{je_1}\ra_G
\ge\la\sigma_0\sigma_{2me_1}\ra_G\tanh\beta_c$, and the first factor is bounded as before, or equals
$1$ if $m=0$. Since $|\partial\Lam_m|\le2d(2m+1)^{d-1}$, the lemma follows.
\end{proof}

Lemma~\ref{lem:lower} is~\cite[Lemma~6.1]{Cerf2015} for pairs on a coordinate axis, with Griffiths'
inequality in place of the Harris inequality and Lemma~\ref{lem:DCT} in place of its percolation
analogue.

\begin{lemma}[Connection in the complement]\label{lem:complement}
Let $d\ge2$, $s\ge1$, $a\in\Z^d$, $b=a+se_1$ and $W=a+\Lam_{2s}$. Let $A\ni a$ and $B\ni b$ be disjoint
subsets of $\Z^d$ such that no edge of $E(W)$ has one endpoint in $A$ and the other in $B$. Then
there are $u\in A\cap W$ and $v\in B\cap W$, and $u',v'\in W\setminus(A\cup B)$ with $u'\sim u$ and
$v'\sim v$, such that
\[
\la\sigma_{u'}\sigma_{v'}\ra_{W\setminus(A\cup B),\beta_c}\ \ge\ \rho_s:=
\frac{c_3\,s^{-2(d-1)}}{\bigl(2d\beta_c(4s+1)^d\bigr)^2}\ \ge\ c\,s^{-(4d-2)} .
\]
\end{lemma}

\begin{proof}
All correlations are at $\beta_c$. Apply Lemma~\ref{lem:SL} in the graph $W$ with $S=W\setminus A$,
which contains $b$ and not $a$:
\[
\la\sigma_b\sigma_a\ra_W\le\beta_c\sum_{\substack{u'\in W\setminus A,\ u\in A\cap W\\ u\sim u'}}
\la\sigma_b\sigma_{u'}\ra_{W\setminus A}\la\sigma_u\sigma_a\ra_W
\le\beta_c\sum_{(u,u')}\la\sigma_{u'}\sigma_b\ra_{W\setminus A}.
\]
By the hypothesis on $A$ and $B$, every $u'$ in this sum lies in $U_W:=W\setminus(A\cup B)$. Apply
Lemma~\ref{lem:SL} again, in the graph $W\setminus A$ with $S=U_W$, which contains $u'$ and not $b$:
\[
\la\sigma_{u'}\sigma_b\ra_{W\setminus A}\le\beta_c\sum_{\substack{v'\in U_W,\ v\in B\cap W\\ v\sim v'}}
\la\sigma_{u'}\sigma_{v'}\ra_{U_W}.
\]
There are at most $2d|W|$ pairs $(u,u')$ and at most $2d|W|$ pairs $(v',v)$. Hence some
$u,u',v',v$ as in the statement satisfy
$\la\sigma_{u'}\sigma_{v'}\ra_{U_W}\ge\la\sigma_a\sigma_b\ra_W/(2d\beta_c|W|)^2$, and
$\la\sigma_a\sigma_b\ra_W\ge c_3s^{-2(d-1)}$ by Lemma~\ref{lem:lower}, applied after a translation with
$j=s$ and $G=W$.
\end{proof}

For $s\ge1$ and $R\ge4s$, recall that $\cF(s,R)$ is the event that $0$ and $se_1$ lie in two distinct
boundary clusters of $\Lam_R$.

\begin{proposition}[Far pair]\label{prop:far}
Let $d\ge2$. There is a constant $C_4=C_4(d)<\infty$ such that for all $s\ge1$ and $R\ge4s$,
\[
\phi^0_{\beta_c}\bigl[\cF(s,R)\bigr]\le C_4\,s^{6d-2}\max_{1\le i\le d}\phi^0_{\beta_c}\bigl[\cA^{(i)}_2(R-2s)\bigr]
\le\sqrt2\,C_4\,\kappa\,s^{6d-2}\sqrt{\frac{\ln R}{R}},
\]
where $\kappa=\kappa(d,p)$ is the constant of Theorem~\ref{thm:twoarm} at $\beta=\beta_c$.
\end{proposition}

\begin{proof}
Fix $M>R$ and write $\Pp=\phi^0_{\Lam_M,\beta_c}$. All the events below depend only on the edges of
$E(\Lam_R)$, and we let $M\to\infty$ at the end. Let $a=0$, $b=se_1$ and $W=\Lam_{2s}\subset\Lam_R$, and
let $C(a)$, $C(b)$ be the clusters of $a$ and $b$ in $\Lam_R$. The event $\cF(s,R)$ is the disjoint
union of the events $\cK(A,B)=\{C(a)=A,\ C(b)=B\}$ over the pairs $(A,B)$ of disjoint connected
subsets of $\Lam_R$ with $a\in A$, $b\in B$, both meeting $\partial\Lam_R$. We treat separately the
pairs for which some edge of $E(W)$ joins $A$ to $B$, and the others.

\emph{Case (i): some edge $f\in E(W)$ has one endpoint in $A$ and the other in $B$.} On $\cK(A,B)$
the event $\cT_f(\Lam_R)$ occurs. So the union of the events $\cK(A,B)$ over the pairs of this case
is contained in $\bigcup_{f\in E(W)}\cT_f(\Lam_R)$.

\emph{Case (ii): no edge of $E(W)$ joins $A$ to $B$.} Let $U=\Lam_R\setminus(A\cup B)$ and
$U_W=W\setminus(A\cup B)$, and let $u,u',v',v$ be the vertices given by
Lemma~\ref{lem:complement}; they depend on $(A,B)$. The event $\cK(A,B)$ is measurable with respect
to the edges of $E(\Lam_R)$ that have an endpoint in $A\cup B$, and none of these is in $E(U)$. By
the domain Markov property, conditionally on the states of all the edges outside $E(U)$, the law of
the configuration on $E(U)$ is an FK-Ising measure on $U$ with some boundary condition. It
dominates $\phi^0_{U,\beta_c}$, whose restriction to $E(U_W)$ dominates $\phi^0_{U_W,\beta_c}$
(Lemma~\ref{lem:fk}(ii) and (iii)). Therefore, by Lemma~\ref{lem:ES}(i) and
Lemma~\ref{lem:complement},
\begin{equation}\label{eq:complement}
\Pp\bigl[u'\lr v'\text{ in }U_W\;\big|\;\cK(A,B)\bigr]\ \ge\ \phi^0_{U_W,\beta_c}[u'\lr v']
=\la\sigma_{u'}\sigma_{v'}\ra_{U_W,\beta_c}\ \ge\ \rho_s .
\end{equation}
For a quadruple $\tau=(u,u',v',v)$ of vertices of $W$ with $u\sim u'$ and $v\sim v'$, let $\cE_\tau$ be
the event that $C(a)$ and $C(b)$ are distinct boundary clusters of $\Lam_R$, that $u\in C(a)$,
$v\in C(b)$ and $u',v'\notin C(a)\cup C(b)$, and that $u'$ is connected to $v'$ in
$W\setminus(C(a)\cup C(b))$. By~\eqref{eq:complement}, for each pair $(A,B)$ of case (ii) and the
corresponding $\tau$ we have $\rho_s\Pp[\cK(A,B)]\le\Pp[\cK(A,B)\cap\cE_\tau]$. Summing over these
pairs, which index disjoint events,
\[
\rho_s\,\Pp\Bigl[\,\bigcup_{\text{case (ii)}}\cK(A,B)\Bigr]\le\Pp\Bigl[\,\bigcup_\tau\cE_\tau\Bigr]
\le\sum_\tau\Pp[\cE_\tau].
\]

\emph{Surgery.} Fix $\tau$. On $\cE_\tau$ the edges $\{u,u'\}$ and $\{v',v\}$ are closed, because each
joins a cluster of the configuration in $\Lam_R$ to a vertex of $\Lam_R$ outside this cluster. Let
$\omega'$ be $\omega$ with the edge $\{v',v\}$ opened. In $\omega'$ the cluster of $u$ in $\Lam_R$ is
still $C(a)$, since no edge with an endpoint in $C(a)$ has changed; the cluster of $u'$ in $\Lam_R$
contains $v'$, $v$ and $C(b)$, hence meets $\partial\Lam_R$ and is different from $C(a)$; and the
edge $\{u,u'\}$ is still closed. So $\omega'\in\cT_{\{u,u'\}}(\Lam_R)$. The map $\omega\mapsto\omega'$ is
injective on $\cE_\tau$, and $\Pp[\omega]\le\frac{2(1-p)}{p}\Pp[\omega']$ by Lemma~\ref{lem:fk}(v).
Hence $\Pp[\cE_\tau]\le\frac{2(1-p)}{p}\Pp[\cT_{\{u,u'\}}(\Lam_R)]$.

\emph{Conclusion.} There are at most $(2d|W|)^2$ quadruples $\tau$. Combining the two cases,
\begin{equation}\label{eq:far-pre}
\Pp\bigl[\cF(s,R)\bigr]\le\Bigl[\,|E(W)|+\frac{2(1-p)}{p}\,\frac{(2d|W|)^2}{\rho_s}\Bigr]
\max_{f\in E(W)}\Pp\bigl[\cT_f(\Lam_R)\bigr].
\end{equation}
Let $f=\{x,x+e_i\}\in E(W)$. Then $x+\Lam_{R-2s}\subset\Lam_R$, so by~\eqref{eq:shrink} the event
$\cT_f(\Lam_R)$ is contained in $\cT_f(x+\Lam_{R-2s})$, the translate by $x$ of
$\cA^{(i)}_2(R-2s)$. Letting $M\to\infty$ in~\eqref{eq:far-pre} and using the translation invariance
of $\phi^0_{\beta_c}$ gives the first inequality of the proposition: the bracket is at most
$Cs^d+Cs^{4d-2}s^{2d}\le C_4s^{6d-2}$. The second inequality is Theorem~\ref{thm:twoarm} with
$m=R-2s\ge R/2$.
\end{proof}

Let us point out where the Ising structure is used. The conditional lower
bound~\eqref{eq:complement} needs only the domain Markov property and the comparison of boundary
conditions, which hold for every random-cluster model with $q\ge1$. The bound $\rho_s$ for the free
measure of the complement needs the Simon--Lieb inequality. This is what replaces the step of
Cerf's proof in which the complement of the two clusters is independent of them.

\section{Proof of Theorem~\ref{thm:A}}\label{sec:proofA}

Write $\phi=\phi^0_{\beta_c}$ and $\pi(N)=\phi[0\lr\partial\Lam_N]$. Let $N\ge5$ and let $s$ be an integer
with $1\le s\le N/5$; put $R=N-s\ge4s$ and $b=se_1$. The events $\{0\lr\partial\Lam_N\}$ and
$\{b\lr b+\partial\Lam_N\}$ are increasing and have the same probability, so by
Lemma~\ref{lem:fk}(i) and (iv),
\[
\pi(N)^2\le\phi\bigl[0\lr\partial\Lam_N,\ b\lr b+\partial\Lam_N\bigr].
\]
On this event, $0$ lies in a boundary cluster of $\Lam_N$ and $b$ in a boundary cluster of
$b+\Lam_N$: follow an open path up to its first visit to the boundary of the box. Both boxes
contain $\Lam_R$, so by the argument for~\eqref{eq:shrink} each of $0$ and $b$
lies in a boundary cluster of $\Lam_R$. If moreover $0$ and $b$ are not connected, these two
clusters are distinct, and $\cF(s,R)$ occurs. Hence
\begin{equation}\label{eq:split2}
\pi(N)^2\le\phi[0\lr b]+\phi\bigl[\cF(s,R)\bigr].
\end{equation}

The event $\{0\lr b\}$ is not local, so we bound the first term through finite boxes. For every
$K$, by Lemma~\ref{lem:ES}(i) and Lemma~\ref{lem:griffiths}(ii),
\[
\phi[0\lr b\text{ in }\Lam_K]=\lim_{M\to\infty}\phi^0_{\Lam_M,\beta_c}[0\lr b\text{ in }\Lam_K]
\le\lim_{M\to\infty}\la\sigma_0\sigma_b\ra_{\Lam_M,\beta_c}=\la\sigma_0\sigma_b\ra_{\beta_c},
\]
and $\phi[0\lr b]=\lim_K\phi[0\lr b\text{ in }\Lam_K]$. With the infrared bound
(Lemma~\ref{lem:IR}) this gives $\phi[0\lr b]\le C_{\mathrm{IR}}s^{-(d-2)}$. For the second term
of~\eqref{eq:split2} we use Proposition~\ref{prop:far}; since $R\ge4N/5$,
\begin{equation}\label{eq:A-main}
\pi(N)^2\le C_{\mathrm{IR}}\,s^{-(d-2)}+C\,s^{6d-2}\sqrt{\frac{\ln N}{N}} .
\end{equation}
Choose $s=\lfloor N^{1/(2(7d-4))}\rfloor$, which is at most $N/5$ for large $N$. Then
$s^{-(d-2)}\le CN^{-(d-2)/(2(7d-4))}$ and $s^{6d-2}N^{-1/2}\le N^{-(d-2)/(2(7d-4))}$, so
\[
\pi(N)^2\le C\sqrt{\ln N}\;N^{-\frac{d-2}{2(7d-4)}} .
\]
This proves the theorem for every $c<(d-2)/(4(7d-4))$ and all large $N$, and the remaining values
of $N$ are absorbed in the constant. \qed

\medskip
The dimension was used only in the first term of~\eqref{eq:A-main}. If, in some dimension $d\ge2$,
one has $\la\sigma_0\sigma_{se_1}\ra_{\beta_c}\le Cs^{-a}$ with $a>0$, the same computation with
$s=\lfloor N^{1/(2(6d-2+a))}\rfloor$ gives $\pi(N)\le C'N^{-c}$ for every $c<a/(4(6d-2+a))$, as stated
in Section~\ref{sec:exponents}.

\section{Double random currents}\label{sec:currents}

For Theorem~\ref{thm:B} we need the two steps of Sections~\ref{sec:twoarm} and~\ref{sec:far} for the
percolation defined by a pair of random currents. We use the notation
of~\cite[Section~2]{ADCS}.

\subsection{Currents, the ghost, and the two facts we use}\label{sec:rc-def}

Fix $L\ge1$ and $\beta>0$. For $v\in\Lam_L$ let $g_v=\#\{y\notin\Lam_L:y\sim v\}$, which is positive
exactly when $v\in\partial\Lam_L$. For a set $G\subset\Lam_L$, let $G^\delta$ be the graph obtained from
$(G,E(G))$ by adding one vertex $\delta$, the \emph{ghost}, and a \emph{ghost edge} $v\delta$ for each
$v\in G\cap\partial\Lam_L$. A \emph{current} on $G$ is a function $n:E(G)\to\N=\{0,1,2,\dots\}$, and a
current on $G^\delta$ is such a function on the edges of $G^\delta$. Its weight is
\[
w_\beta(n)=\prod_{e\in E(G)}\frac{\beta^{n(e)}}{n(e)!}\ \prod_{v\in G\cap\partial\Lam_L}\frac{(\beta g_v)^{n(v\delta)}}{n(v\delta)!},
\]
the second product being absent for currents on $G$. The set of \emph{sources} $\partial n$ is the set
of vertices $v\in G$ at which the sum of $n$ over the edges at $v$, the ghost edge included, is odd.
As in~\cite{ADCS}, the ghost is never listed as a source; for a current on $G^\delta$ the flux into
$\delta$ has the parity of $|\partial n|$. For $S\subset G$ we write $P^S_G$ and $P^S_{G^\delta}$ for the
probability measures on currents on $G$, respectively on $G^\delta$, with $\partial n=S$, that are
proportional to $w_\beta$. We set
\[
P^0_{\Lam_L}=P^\emptyset_{\Lam_L},\qquad P^+_{\Lam_L}=P^\emptyset_{\Lam_L^\delta},\qquad
\PL=P^0_{\Lam_L}\otimes P^+_{\Lam_L}.
\]
We also write $\la\cdot\ra_{G^\delta,\beta}$ for the Ising measure $\la\cdot\ra_{G,\beta,h}$ with field
$h_v=\beta g_v$; for $G=\Lam_L$ it is $\la\cdot\ra^+_{\Lam_L,\beta}$.

Let $n_1$ be a current on $G$ and $n_2$ a current on $G^\delta$. An edge $e\in E(G)$ is \emph{open} if
$n_1(e)+n_2(e)>0$, and the \emph{clusters} of $(n_1,n_2)$ are the connected components of $G$ with
its open edges; ghost edges are not used to connect. A cluster is \emph{ghost-connected} if it
contains a vertex $v$ with $n_2(v\delta)>0$, and $x\lr\delta$ means that the cluster of $x$ is
ghost-connected; this is the event denoted in the same way in~\cite{ADCS}. For an edge $e\in E(G)$
and vertices $x,y\in G$, let
\begin{align*}
\cT^\delta_e&=\{e\text{ is closed and its endpoints lie in two distinct ghost-connected clusters}\},\\
\cT^\delta(x,y)&=\{\text{the clusters of }x\text{ and }y\text{ are distinct and both ghost-connected}\}.
\end{align*}

\begin{lemma}[Switching lemma~\cite{GHS,Aizenman1982,ADCS}]\label{lem:switch}
For every $G\subset\Lam_L$ and $x,y\in G$,
\[
P^\emptyset_G\otimes P^\emptyset_{G^\delta}\bigl[x\text{ and }y\text{ are in the same cluster}\bigr]
=\la\sigma_x\sigma_y\ra_{G,\beta}\,\la\sigma_x\sigma_y\ra_{G^\delta,\beta}.
\]
In particular this probability is at least $\la\sigma_x\sigma_y\ra_{G,\beta}^2$ and at most
$\la\sigma_x\sigma_y\ra_{G,\beta}$.
\end{lemma}

The identity follows from~\cite[Lemma~2.2]{ADCS}, which is stated for an arbitrary nested pair of
finite graphs and is applied here to $G\subset G^\delta$, together with the representation of
correlations by currents~\cite[(2.3), (2.4)]{ADCS}; for $G=\Lam_L$ it is~\cite[(3.1), (3.2)]{ADCS}.
The lower bound is Lemma~\ref{lem:griffiths}(ii).

\begin{lemma}[Parity structure]\label{lem:parity}
Let $n_1$ and $n_2$ be independent currents with laws $P^{S_1}_G$ and $P^{S_2}_{G^\delta}$. Conditionally
on the parities of all the variables $n_1(e)$ and $n_2(e)$ and on the values of $n_2$ on the ghost
edges, the edges of $E(G)$ are open independently of each other; an edge at which $n_1$ and $n_2$
are both even is open with probability $\tilde p:=\tanh^2\beta$, and every other edge is open.
\end{lemma}

\begin{proof}
The constraint $\partial n=S$ depends on $n$ only through the parities of its values, and $w_\beta$ is
a product over the edges. So, conditionally on the parities, the values of a current at different
edges are independent, and a value on an edge of $E(G)$ that is even equals $0$ with probability
$1/\cosh\beta$. An edge at which both currents are even is therefore closed with probability
$1/\cosh^2\beta$, and an edge at which one of them is odd is open.
\end{proof}

\subsection{Two arms at an edge}

\begin{lemma}[Two arms at an edge, double currents]\label{lem:twoarm-rc}
Let $d\ge2$, $\beta>0$ and $L>n\ge1$. Let $S_1\subset\Lam_L$ have even cardinality, let
$S_2\subset\Lam_L$, and let $\mathbf P=P^{S_1}_{\Lam_L}\otimes P^{S_2}_{\Lam_L^\delta}$. Then, with
$2t^2=3d\ln(2n+1)+\ln(4d^2)$,
\[
\sum_{e\in E(\Lam_n)}\mathbf P\bigl[\cT^\delta_e\bigr]\le\frac{1}{\tilde p}\Bigl[2dt\,(2n+1)^{d-1/2}+1\Bigr]
\le C_5\sqrt{\ln n}\;n^{d-1/2}\qquad(n\ge2),
\]
where $C_5$ depends only on $d$ and $\beta$.
\end{lemma}

\begin{proof}
Condition on the environment that consists of the parities of $n_1$ and $n_2$ on $E(\Lam_L)$, the
values of $n_2$ on the ghost edges, and the states (open or closed) of the edges outside
$E(\Lam_n)$ at which both currents are even. By Lemma~\ref{lem:parity}, given this environment the
configuration of open edges of $E(\Lam_L)$ is as in Lemma~\ref{lem:ggr}, with
\[
\Gamma=\bigl(\Lam_L,E(\Lam_L)\bigr),\quad E_0=\{e\in E(\Lam_n):n_1(e)\text{ and }n_2(e)\text{ are even}\},\quad
\partial=\{v:n_2(v\delta)>0\}\subset\partial\Lam_L,
\]
$\eta$ the states of all the other edges, which are now fixed, and $\tilde p$ in place of $p$. The
$\partial$-clusters are the ghost-connected clusters, and a closed edge is even for both currents, so
$\cH=\{e\in E(\Lam_n):\cT^\delta_e\text{ occurs}\}$. A $\partial$-cluster with $k(C)\ge1$ meets $\Lam_n$ and
$\partial\Lam_L$; since $n<L$ it contains a vertex of $\partial\Lam_n$, so we may take
$N_{\max}=|\partial\Lam_n|$. With $|E_0|\le d(2n+1)^d$ and $|V_0|\le(2n+1)^d$, Lemma~\ref{lem:ggr}(ii)
gives the bound exactly as in Section~\ref{sec:twoarm}, and we average over the environment.
\end{proof}

\subsection{From a far pair to an edge}

\begin{lemma}[Markov property of clusters]\label{lem:markov}
Let $A,B\subset\Lam_L$ be disjoint, let $G_c=\Lam_L\setminus(A\cup B)$, and let $\cK$ be the event that
every edge of $E(\Lam_L)$ with exactly one endpoint in $A$, or exactly one endpoint in $B$, is
closed. Under $\PL$, conditionally on $\cK$ and on the values of $n_1$ and $n_2$ on all the edges,
ghost edges included, that have an endpoint in $A\cup B$, the restriction of $(n_1,n_2)$ to
$E(G_c)$ and to the ghost edges at the vertices of $G_c$ has law
$P^\emptyset_{G_c}\otimes P^\emptyset_{G_c^\delta}$.
\end{lemma}

\begin{proof}
On $\cK$ both currents vanish on the edges that separate $A$, $B$ and $G_c$ from each other. Each
current then splits into three parts, carried by $A$, $B$ and $G_c$, each part of $n_2$ including
the ghost edges at its own vertices. The weight $w_\beta$ is the product of the weights of the
parts. The condition $\partial n_1=\emptyset$ is the conjunction of the same condition for each part,
because the separating edges carry $0$. The same holds for $n_2$: the condition is imposed at the
vertices of $\Lam_L$ only, and the condition at a vertex involves the part that contains it. Hence
on $\cK$ the three parts are independent, and the part carried by $G_c$ has the law stated.
\end{proof}

\begin{lemma}[Far pair, double currents]\label{lem:far-rc}
Let $d\ge2$ and $\beta=\beta_c$. There is a constant $C_6=C_6(d)$ such that for all $L\ge1$,
$x\in\Lam_L$ and $j\ge1$ with $W:=x+\Lam_{2j}\subset\Lam_L$, and for $y=x+je_1$,
\[
\PL\bigl[\cT^\delta(x,y)\bigr]\le C_6\,j^{9d-4}\sum_{f\in E(W)}\PL\bigl[\cT^\delta_f\bigr].
\]
\end{lemma}

\begin{proof}
The event $\cT^\delta(x,y)$ is the disjoint union, over the pairs $(A,B)$ of disjoint connected subsets
of $\Lam_L$ with $x\in A$ and $y\in B$, of the events $\cK^\delta(A,B)$ that the clusters of $x$ and $y$
are $A$ and $B$ and that both are ghost-connected.

\emph{Case (i): some edge $f\in E(W)$ joins $A$ to $B$.} Then $\cT^\delta_f$ occurs on $\cK^\delta(A,B)$.

\emph{Case (ii): no edge of $E(W)$ joins $A$ to $B$.} Let $G_c=\Lam_L\setminus(A\cup B)$, and let
$u,u',v',v$ be given by Lemma~\ref{lem:complement} with $a=x$, $b=y$ and $s=j$. Thus
$u',v'\in W\setminus(A\cup B)\subset G_c$ and, by Lemma~\ref{lem:griffiths}(ii),
$\la\sigma_{u'}\sigma_{v'}\ra_{G_c,\beta_c}\ge\la\sigma_{u'}\sigma_{v'}\ra_{W\setminus(A\cup B),\beta_c}\ge\rho_j$.
The event $\cK^\delta(A,B)$ is the intersection of the event $\cK$ of Lemma~\ref{lem:markov} with an
event that is measurable with respect to the values of the currents on the edges with an endpoint
in $A\cup B$. On $\cK^\delta(A,B)$ the clusters contained in $G_c$ are the clusters of the restriction of
$(n_1,n_2)$ to $G_c$. By Lemma~\ref{lem:markov} and Lemma~\ref{lem:switch} applied in $G_c$,
\[
\PL\bigl[u'\text{ and }v'\text{ are in the same cluster}\;\big|\;\cK^\delta(A,B)\bigr]
\ \ge\ \la\sigma_{u'}\sigma_{v'}\ra_{G_c,\beta_c}^2\ \ge\ \rho_j^2 .
\]
The connecting path may leave $W$; this does not matter. For a quadruple $\tau=(u,u',v',v)$ of
vertices of $W$ with $u\sim u'$ and $v\sim v'$, let $\cE_\tau$ be the event that $\cT^\delta(x,y)$ occurs,
that $u$ is in the cluster of $x$ and $v$ in the cluster of $y$, that $u'$ and $v'$ are in neither
of these two clusters, and that $u'$ and $v'$ are in the same cluster. Summing over the pairs
$(A,B)$ of case (ii), as in the proof of Proposition~\ref{prop:far},
\[
\rho_j^2\,\PL\Bigl[\,\bigcup_{\text{case (ii)}}\cK^\delta(A,B)\Bigr]\le\sum_\tau\PL[\cE_\tau].
\]

\emph{Surgery.} On $\cE_\tau$ the edges $\{u,u'\}$ and $\{v',v\}$ are closed. Let $n_1'$ be $n_1$ with
the value on $\{v',v\}$ changed from $0$ to $2$. Then $n_1'$ is sourceless,
$w_\beta(n_1')=\frac{\beta_c^2}{2}w_\beta(n_1)$, and the map $(n_1,n_2)\mapsto(n_1',n_2)$ is injective. In
$(n_1',n_2)$ the cluster of $u$ is unchanged, and it is ghost-connected; the cluster of $u'$ now
contains $v'$, $v$ and the former cluster of $y$, so it is ghost-connected and different from the
cluster of $u$; and the edge $\{u,u'\}$ is still closed. So $(n_1',n_2)\in\cT^\delta_{\{u,u'\}}$, and
$\PL[\cE_\tau]\le\frac{2}{\beta_c^2}\PL[\cT^\delta_{\{u,u'\}}]$.

\emph{Conclusion.} For each ordered pair $(u,u')$ there are at most $2d|W|$ choices of $(v',v)$, and
each edge of $E(W)$ gives two ordered pairs. With case (i),
\[
\PL\bigl[\cT^\delta(x,y)\bigr]\le\Bigl[1+\frac{2}{\beta_c^2}\,\frac{4d|W|}{\rho_j^2}\Bigr]\sum_{f\in E(W)}\PL\bigl[\cT^\delta_f\bigr],
\]
and the bracket is at most $C_6\,j^{2(4d-2)+d}=C_6\,j^{9d-4}$.
\end{proof}

\subsection{The connection to the ghost, averaged over the bulk}

\begin{lemma}[Bulk average]\label{lem:bulk}
Let $d\ge3$, $\beta=\beta_c$, and $\gamma_L(x)=\PL[x\lr\delta]$ for $x\in\Lam_L$. There is a constant
$C_7<\infty$ such that for all $r\ge2$ and $L\ge16r$, with $B_z=\{z+ke_1:0\le k<r\}$ and
$\bar\gamma_z=r^{-1}\sum_{x\in B_z}\gamma_L(x)$,
\[
\frac{1}{|\Lam_{\lfloor L/2\rfloor}|}\sum_{z\in\Lam_{\lfloor L/2\rfloor}}\bar\gamma_z^{\,2}
\le C_7\Bigl[\frac{\ln r}{r}+r^{10d-4}\sqrt{\frac{\ln L}{L}}\Bigr].
\]
\end{lemma}

\begin{proof}
Fix $z\in\Lam_{\lfloor L/2\rfloor}$ and let $X=\sum_{x\in B_z}\1[x\lr\delta]$. By the Cauchy--Schwarz
inequality, as in~\cite[(3.4)]{ADCS},
\[
(r\bar\gamma_z)^2=(\E X)^2\le\E[X^2]=\sum_{x,y\in B_z}\PL[x\lr\delta,\ y\lr\delta].
\]
The terms with $x=y$ contribute at most $r$. For $x\ne y$, either $x$ and $y$ are in the same
cluster, or $\cT^\delta(x,y)$ occurs. By Lemma~\ref{lem:switch} with $G=\Lam_L$,
Lemma~\ref{lem:griffiths}(ii) and the infrared bound,
\begin{align*}
\PL[x\text{ and }y\text{ are in the same cluster}]&\le\la\sigma_x\sigma_y\ra_{\Lam_L,\beta_c}
\le\la\sigma_x\sigma_y\ra_{\beta_c}\\
&\le C_{\mathrm{IR}}|x-y|^{-(d-2)}\le C_{\mathrm{IR}}|x-y|^{-1},
\end{align*}
and $\sum_{x\ne y\in B_z}|x-y|^{-1}\le2r(1+\ln r)$. For the other term, order the pair so that
$y=x+je_1$ with $1\le j<r$; then $x+\Lam_{2j}\subset W_z:=z+\Lam_{3r}\subset\Lam_L$, and
Lemma~\ref{lem:far-rc} gives
$\PL[\cT^\delta(x,y)]\le C_6r^{9d-4}\sum_{f\in E(W_z)}\PL[\cT^\delta_f]$. Altogether,
\[
\bar\gamma_z^{\,2}\le\frac{1+2C_{\mathrm{IR}}(1+\ln r)}{r}+C_6\,r^{9d-4}\sum_{f\in E(W_z)}\PL\bigl[\cT^\delta_f\bigr].
\]
Now average over $z\in\Lam_{\lfloor L/2\rfloor}$. Every $W_z$ is contained in $\Lam_n$ with
$n=\lfloor L/2\rfloor+3r<L$, and each edge lies in $W_z$ for at most $|\Lam_{3r}|$ values of $z$. By
Lemma~\ref{lem:twoarm-rc} for the sourceless pair,
\[
\frac{1}{|\Lam_{\lfloor L/2\rfloor}|}\sum_z\sum_{f\in E(W_z)}\PL\bigl[\cT^\delta_f\bigr]
\le\frac{|\Lam_{3r}|}{|\Lam_{\lfloor L/2\rfloor}|}\,C_5\sqrt{\ln n}\;n^{d-1/2}\le C\,r^d\sqrt{\frac{\ln L}{L}} .\qedhere
\]
\end{proof}

No FKG inequality is available for random currents, which is why the Cauchy--Schwarz inequality
replaces the FKG split in this proof; cf.~\cite[Remark~3.2]{ADCS}.

\section{Mixing of the energy, and proof of Theorem~\ref{thm:B}}\label{sec:proofB}

For a finite set $\Lam\subset\Z^d$ and an edge $e=\{x,y\}\in E(\Lam)$, let
\[
D_e(\Lam)=\la\sigma_x\sigma_y\ra^+_{\Lam,\beta_c}-\la\sigma_x\sigma_y\ra_{\Lam,\beta_c}\ \ge0 .
\]

\begin{lemma}[Aizenman, Duminil-Copin and Sidoravicius~\cite{ADCS}]\label{lem:adcs}
Let $\beta>0$, $L\ge1$, and let $x,y\in\Lam_L$ be neighbours. Then
\[
\la\sigma_x\sigma_y\ra^+_{\Lam_L,\beta}-\la\sigma_x\sigma_y\ra_{\Lam_L,\beta}\le
\frac{1}{\tanh(\beta/2)}\;P^0_{\Lam_L}\otimes P^+_{\Lam_L}[x\lr\delta].
\]
\end{lemma}

This is~\cite[(3.10)]{ADCS}, an inequality established in the proof of Theorem~1.2 there, for the
path from $x$ to $y$ that consists of the single edge $\{x,y\}$. For this path the constant
$\Gamma_{x,y}$ of~\cite[(3.8)]{ADCS} is $\min\{\tanh\beta,(\cosh\beta-1)/\sinh\beta\}=\tanh(\beta/2)$. The
argument there is as follows. By the switching lemma, the difference on the left equals the total
weight of the pairs $(n_1,n_2)$, with $n_1$ a sourceless current on $\Lam_L$ and $n_2$ a current on
$\Lam_L^\delta$ with sources $x$ and $y$, in which $x$ and $y$ are not connected in $\Lam_L$, divided by
the total weight of the sourceless pairs~\cite[(3.6)]{ADCS}. In such a pair $x$ is connected to the
ghost. Changing the parity of $n_2$ on the edge $\{x,y\}$ maps these pairs to sourceless pairs in
which $x$ is still connected to the ghost, and the comparison of the weights costs the factor
$\Gamma_{x,y}$~\cite[(3.8), (3.9)]{ADCS}.

\begin{lemma}[The energy at a bulk edge]\label{lem:energy}
Let $d\ge3$ and $c_8<\dfrac{1}{8(10d-3)}$. There is a constant $C_8<\infty$ such that for all
$L\ge1$ and all $i$,
\[
D_{\{0,e_i\}}(\Lam_{2L})\le C_8L^{-c_8}.
\]
Consequently there is $C_8'<\infty$ such that $D_e(\Lam)\le C_8'n^{-c_8}$ for every $n\ge1$, every
edge $e=\{x,x+e_i\}$ and every finite set $\Lam\supset x+\Lam_n$.
\end{lemma}

\begin{proof}
By symmetry take $i=1$, and write $e_0=\{0,e_1\}$.

(a) \emph{Monotonicity in the domain.} If $e\in E(\Lam)$ and $\Lam\subset\Lam'$, then
$D_e(\Lam')\le D_e(\Lam)$: the correlation with plus boundary condition decreases when the domain
grows, by Lemma~\ref{lem:griffiths}(iii), and the correlation with free boundary condition
increases, by Lemma~\ref{lem:griffiths}(ii). For $w\in\Lam_{L-1}$ we have
$e_0\in E(\Lam_L-w)$ and $\Lam_L-w\subset\Lam_{2L}$, hence
\[
D_{e_0}(\Lam_{2L})\le D_{e_0}(\Lam_L-w)=D_{e_0+w}(\Lam_L).
\]

(b) \emph{The inequality of Lemma~\ref{lem:adcs}}, applied to the neighbours $w$ and $w+e_1$,
gives
\[
D_{e_0+w}(\Lam_L)\le\frac{\gamma_L(w)}{\tanh(\beta_c/2)} .
\]

(c) \emph{Average.} Let $2\le r\le L/16$. Averaging (a) and (b) over $w=z+ke_1$ with
$z\in\Lam_{\lfloor L/2\rfloor}$ and $0\le k<r$, and then using Jensen's inequality and
Lemma~\ref{lem:bulk},
\[
D_{e_0}(\Lam_{2L})\le\frac{1}{\tanh(\beta_c/2)}\,\frac{1}{|\Lam_{\lfloor L/2\rfloor}|}\sum_z\bar\gamma_z
\le C\Bigl[\frac{\ln r}{r}+r^{10d-4}\sqrt{\frac{\ln L}{L}}\Bigr]^{1/2}.
\]
With $r=\lfloor L^{1/(4(10d-3))}\rfloor$ and $L$ large, both terms in the bracket are at most
$CL^{-1/(4(10d-3))}\ln L$. This gives the first statement for large $L$, and the other values of
$L$ are absorbed in $C_8$.

For the second statement let $n\ge2$. By (a) and translation invariance,
\[
D_e(\Lam)\le D_e(x+\Lam_n)=D_{\{0,e_i\}}(\Lam_n)\le D_{\{0,e_i\}}(\Lam_{2\lfloor n/2\rfloor}),
\]
and the first statement applies with $L=\lfloor n/2\rfloor$. For $n=1$ we use $D_e(\Lam)\le1$.
\end{proof}

\begin{proof}[Proof of Proposition~\ref{prop:D}]
Let $p=1-e^{-2\beta_c}$, $n\ge2$, $\Lam=\Lam_{2n}$ and $e=\{x,x+e_i\}\in E(\Lam_n)$; write $y=x+e_i$. The
lower bound is the comparison of boundary conditions, Lemma~\ref{lem:fk}(iii). For the upper
bound, $e\in E(\Lam_{2n-1})$, and by Lemma~\ref{lem:ES},
\[
\phi^1_{\Lam}[\omega_e=1]-\phi^0_{\Lam}[\omega_e=1]
=\frac p2\Bigl(\la\sigma_x\sigma_y\ra^+_{\Lam_{2n-1},\beta_c}-\la\sigma_x\sigma_y\ra_{\Lam_{2n},\beta_c}\Bigr)
\le\frac p2\,D_e(\Lam_{2n-1}),
\]
where we used $\la\sigma_x\sigma_y\ra_{\Lam_{2n}}\ge\la\sigma_x\sigma_y\ra_{\Lam_{2n-1}}$
(Lemma~\ref{lem:griffiths}(ii)). Since $x+\Lam_{n-1}\subset\Lam_{2n-1}$, Lemma~\ref{lem:energy} gives
$D_e(\Lam_{2n-1})\le C_8'(n-1)^{-c_8}$. This proves the proposition with any exponent
$c=c_8<1/(8(10d-3))$; the case $n=1$ is absorbed in the constant.
\end{proof}

\begin{lemma}[Local mixing]\label{lem:local}
Let $d\ge3$ and let $c_8$ be as in Lemma~\ref{lem:energy}. There is a constant $C_9<\infty$ such that
for every $N\ge4$, every set $W\subset\Lam_{\lfloor N/2\rfloor}$ and every event $\cE$ that is measurable
with respect to $(\omega_e)_{e\in E(W)}$,
\[
\bigl|\phi^1_{\Lam_N,\beta_c}[\cE]-\phi^0_{\beta_c}[\cE]\bigr|\le C_9\,|E(W)|\,N^{-c_8}.
\]
\end{lemma}

\begin{proof}
By Lemma~\ref{lem:fk}(iv),
$\phi^0_{\Lam_N,\beta_c}\stle\phi^0_{\beta_c}|_{E(\Lam_N)}\stle\phi^1_{\Lam_N,\beta_c}$. By Strassen's
theorem~\cite[Section~2.1]{GrimmettRCM} there is a coupling $(\omega,\omega^1)$ of
$\phi^0_{\beta_c}|_{E(\Lam_N)}$ and $\phi^1_{\Lam_N,\beta_c}$ with $\omega\le\omega^1$. For an edge
$e=\{x,x+e_i\}\in E(\Lam_{\lfloor N/2\rfloor})$, with $p=1-e^{-2\beta_c}$,
\[
\Pp(\omega_e\ne\omega^1_e)=\phi^1_{\Lam_N,\beta_c}[\omega_e=1]-\phi^0_{\beta_c}[\omega_e=1]
\le\phi^1_{\Lam_N,\beta_c}[\omega_e=1]-\phi^0_{\Lam_N,\beta_c}[\omega_e=1]\le\frac p2\,D_e(\Lam_{N-1}),
\]
the last step as in the proof of Proposition~\ref{prop:D}. Since
$x+\Lam_{\lceil N/2\rceil-1}\subset\Lam_{N-1}$, Lemma~\ref{lem:energy} bounds the right-hand side by
$CN^{-c_8}$. A union bound over $e\in E(W)$ bounds the probability that $\omega$ and $\omega^1$ differ
on $E(W)$.
\end{proof}

\begin{proof}[Proof of Theorem~\ref{thm:B}]
Let $N$ be large, let $\mu=\la\sigma_0\ra^+_{\Lam_{2N},\beta_c}$, and let $s,r$ be integers with $s\ge1$ and
$4s\le r\le N/4$. Put $a=0$, $b=se_1$ and $W=\Lam_r$. For $z\in\{a,b\}$ the box $z+\Lam_{2N}$ contains
$\Lam_N$, so by Lemma~\ref{lem:griffiths}(iii),
$\la\sigma_z\ra^+_{\Lam_{N-1},\beta_c}\ge\la\sigma_z\ra^+_{\Lam_N,\beta_c}\ge\la\sigma_z\ra^+_{z+\Lam_{2N},\beta_c}=\mu$. By
Lemma~\ref{lem:ES}(ii), which applies since $a,b\in\Lam_{N-1}$, and by the FKG inequality for
$\phi^1_{\Lam_N,\beta_c}$,
\[
\mu^2\le\phi^1_{\Lam_N,\beta_c}[a\lr\partial\Lam_N]\;\phi^1_{\Lam_N,\beta_c}[b\lr\partial\Lam_N]
\le\phi^1_{\Lam_N,\beta_c}\bigl[a\lr\partial\Lam_N,\ b\lr\partial\Lam_N\bigr].
\]
On the last event $a$ and $b$ lie in boundary clusters of $\Lam_N$, hence of $W$,
by the argument for~\eqref{eq:shrink}. So either $\cE_1=\{a\lr b\text{ in }W\}$ occurs, or
$\cE_2=\cF(s,r)$ occurs. Both events are measurable with respect to the edges of $E(W)$, and
$W\subset\Lam_{\lfloor N/2\rfloor}$. By Lemma~\ref{lem:local}, then the bound
$\phi^0_{\beta_c}[a\lr b]\le C_{\mathrm{IR}}s^{-(d-2)}$ of Section~\ref{sec:proofA} and
Proposition~\ref{prop:far},
\[
\mu^2\le\phi^0_{\beta_c}[\cE_1]+\phi^0_{\beta_c}[\cE_2]+2C_9|E(W)|N^{-c_8}
\le C_{\mathrm{IR}}\,s^{-(d-2)}+C\,s^{6d-2}\sqrt{\frac{\ln r}{r}}+C\,r^dN^{-c_8}.
\]
Choose $r=\lfloor N^{c_8/(2d)}\rfloor$ and $s=\lfloor r^{1/(2(7d-4))}\rfloor$. Then
\[
\mu^2\le C\sqrt{\ln N}\;N^{-\frac{(d-2)c_8}{4d(7d-4)}}+C\,N^{-c_8/2},
\]
so that $\la\sigma_0\ra^+_{\Lam_{2N},\beta_c}\le CN^{-c'}$ for every $c'<(d-2)c_8/(8d(7d-4))$. Since $c_8$
is any number below $1/(8(10d-3))$, every $c'<(d-2)/(64d(7d-4)(10d-3))$ is allowed. Boxes of odd
radius are covered by Lemma~\ref{lem:griffiths}(iii), and small $N$ by the constant. This proves
$\la\sigma_0\ra^+_{\Lam_N,\beta_c}\le CN^{-c'}$ for all $N\ge1$. Finally, by Lemma~\ref{lem:ES}(ii),
$\phi^1_{\Lam_N,\beta_c}[0\lr\partial\Lam_N]=\la\sigma_0\ra^+_{\Lam_{N-1},\beta_c}\le C(N-1)^{-c'}\le2^{c'}CN^{-c'}$
for $N\ge2$, and the case $N=1$ is absorbed in the constant.
\end{proof}

\section{Proof of Corollary~\ref{cor:C}}\label{sec:proofC}

Let $h\in(0,1]$ and $n\ge1$, and let $G\subset\Z^d$ be a finite set containing $\Lam_{n+1}$. For
$t\in[0,1]$ let $h^t$ be the field on $G$ that equals $th$ on $\Lam_n$ and $h$ on $G\setminus\Lam_n$.
Differentiating in $t$,
\[
\frac{d}{dt}\la\sigma_0\ra_{G,\beta_c,h^t}=h\sum_{x\in\Lam_n}\la\sigma_0;\sigma_x\ra_{G,\beta_c,h^t}
\le h\sum_{x\in\Lam_n}\la\sigma_0\sigma_x\ra_{G,\beta_c}\le h\sum_{x\in\Lam_n}\la\sigma_0\sigma_x\ra_{\beta_c}\le Chn^2 .
\]
The first inequality is $\la\sigma_x;\sigma_y\ra_{G,\beta,h}\le\la\sigma_x\sigma_y\ra_{G,\beta}$ for
non-negative fields, which is~\cite[Proposition~2.5]{vEGPS} and goes back
to~\cite[Proposition~4.7]{AizenmanFernandez1986}; the second is Lemma~\ref{lem:griffiths}(ii); the
third is the infrared bound, since $\sum_{x\in\Lam_n}(1\vee|x|)^{-(d-2)}\le Cn^2$. At $t=0$ the field
vanishes on $\Lam_n$, and by Lemma~\ref{lem:griffiths}(ii) the magnetization at $0$ does not
decrease when the field on $G\setminus\Lam_n$ is sent to $+\infty$, which freezes all the neighbours
of $\Lam_n$ to $+1$. Hence $\la\sigma_0\ra_{G,\beta_c,h^0}\le\la\sigma_0\ra^+_{\Lam_n,\beta_c}$, and integrating
over $t\in[0,1]$,
\[
\la\sigma_0\ra_{G,\beta_c,h}\le\la\sigma_0\ra^+_{\Lam_n,\beta_c}+Chn^2 .
\]
Letting $G\uparrow\Z^d$ and using Theorem~\ref{thm:B},
$\la\sigma_0\ra_{\beta_c,h}\le Cn^{-c'}+Chn^2$. With $n=\lceil h^{-1/(2+c')}\rceil$ both terms are at most
$Ch^{c'/(2+c')}$. \qed

\medskip
This is the computation by which~\cite[proof of Theorem~1.1, (3.1)--(3.3)]{vEGPS} deduces a lower bound on
$\la\sigma_0\ra^+_{\Lam_n,\beta_c}$ from a lower bound on the magnetization in a field, run in the
opposite direction.

\section{Remarks}\label{sec:remarks}

\subsection{Bernoulli percolation: two-point function and one-arm probability}
\label{sec:bernoulli}

The proof of Theorem~\ref{thm:A} uses three properties that are specific to the Ising model: the
Edwards--Sokal coupling (for Theorem~\ref{thm:twoarm}), the Simon--Lieb inequality (for
Lemma~\ref{lem:complement}) and the infrared bound. For Bernoulli percolation the first two are
replaced by independence, and the corresponding statements are those of Cerf~\cite{Cerf2015}. What
remains is a conditional statement, which we record because we have not found it stated in this
form; it is implicit in~\cite[Section~10]{Cerf2015}, where the same steps are used to bound the
two-point function from below when there is an infinite cluster.

Consider Bernoulli site percolation on $\Z^d$, $d\ge2$, at its critical point $p_c$, with law
$\Pp_{p_c}$, and let $\pi(N)=\Pp_{p_c}[0\lr\partial\Lam_N]$ and $\tau(x,y)=\Pp_{p_c}[x\lr y]$.

\begin{proposition}\label{prop:bernoulli}
There is a constant $C=C(d)<\infty$ such that for all $N\ge4$ and all integers $1\le s\le N/4$,
\[
\pi(N)^2\le\tau(0,se_1)+C\,s^{2d^2}\,\frac{\ln N}{\sqrt N}.
\]
Consequently, if $\tau(0,se_1)\le C_0s^{-a}$ for some $a>0$ and all $s\ge1$, then there are
$c=c(d,a)>0$ and $C'<\infty$ such that $\pi(N)\le C'N^{-c}$ for all $N\ge1$.
\end{proposition}

\begin{proof}
Let $b=se_1$. By the Harris inequality~\cite{Harris1960} and translation invariance,
\[
\pi(N)^2\le\Pp_{p_c}[0\lr\partial\Lam_N,\ b\lr b+\partial\Lam_N].
\]
On this event $0$ and $b$ are both
connected to $\partial\Lam_{N-s}$ inside $\Lam_{N-s}$. So either they are connected to each other, or
their clusters in $\Lam_{N-s}$ are disjoint and both meet $\partial\Lam_{N-s}$; the latter is the event
$\mathrm{two\text{-}arms}(\Lam_s,0,b,N-2s)$ of~\cite[Definition~7.1]{Cerf2015}.
By~\cite[Lemma~7.2]{Cerf2015}, applied with $n=k=s$ and $\ell=N-2s$, its probability is at most
\[
\frac{3^{4d}}{p_c}\,(2s)^{2d}\;\frac{\Pp_{p_c}[\mathrm{two\text{-}arms}(0,N-3s)]}{\Pp_{p_c}[0\lr b\text{ in }\Lam_{2s}]}
\le C\,s^{2d}\cdot\frac{\ln N}{\sqrt N}\cdot s^{2d(d-1)},
\]
where we used~\cite[Proposition~5.3]{Cerf2015} for the numerator, with $N-3s\ge N/4$,
and~\cite[Lemma~6.1]{Cerf2015} for the denominator. This is the first statement. For the second,
take $s=\lfloor N^{1/(2(2d^2+a))}\rfloor$.
\end{proof}

We expect the same statement for bond percolation, with another power of $s$; the proof should be
a transcription, for which Lemma~\ref{lem:ggr} with $E_0=E$ and the proof of
Proposition~\ref{prop:far} with independence in place of~\eqref{eq:complement} can be used. We do
not write it out.

Proposition~\ref{prop:bernoulli} is of interest below the range of the lace expansion, and in
particular for $d=3$. There, the absence of an infinite cluster at $p_c$ follows from the reduction
of Kozma and Nitzan~\cite{KozmaNitzan2024} to a correlation inequality, which has since been
proved in several forms~\cite{Leder2026,OpenAIZ3,BlancRenaudie2026,Gouere2026} (see
also~\cite{Pei2026LR} for long-range models), and the only quantitative bound that we know of is
$\pi(N)\le\exp(-c\log^*N)$, with $\log^*$ the iterated logarithm~\cite{PeiRate}. We do not know of
any polynomial upper bound on the critical two-point function in these dimensions; by
Proposition~\ref{prop:bernoulli}, such a bound along one coordinate axis would give a polynomial
bound on $\pi(N)$. A related inequality of Hermon and
Hutchcroft~\cite[Lemma~1.6]{HermonHutchcroft}, valid on general graphs for $p<p_c$, bounds the
tail of the cluster volume in terms of the two-point function at distance $k$ and of a two-arm
type probability, with a factor that grows exponentially in $k$; in Cerf's reduction the factor
is polynomial.

Theorem~\ref{thm:B} has no such counterpart: its proof uses the switching lemma.

\subsection{Other random-cluster models}\label{sec:otherq}

By Remark~\ref{rem:potts} the two-arm bound is not special to $q=2$. In the reduction to an
edge, the conditional lower bound~\eqref{eq:complement} holds for every $q\ge1$; what is missing
for $q\ne2$ is a lower bound for the free measure in the complement of two clusters, the role
played here by the Simon--Lieb inequality, and an upper bound on the two-point function. This is
consistent with what happens when the transition is discontinuous: the wired measure then has an
infinite cluster at the transition point, its two-point function does not decay, and it is this
input, not the two-arm bound, that fails.

\subsection{What the method does not give}\label{sec:limits}

\begin{itemize}
\item \emph{Exponents of a realistic size.} The exponents are $c<1/68$ and $c'<1/88128$ for $d=3$,
while the lower bounds recalled in Section~\ref{sec:related} are $N^{-1}$ for the plus boundary
condition and, conditionally, $N^{-5/4+o(1)}$ in infinite volume.
\item \emph{The tail of the cluster volume} $\phi_{\beta_c}[|C(0)|\ge n]$, and statements near
$\beta_c$.
\item \emph{Other values of $q$}, for the reasons given in Section~\ref{sec:otherq}.
\end{itemize}

{\small\raggedright

}

\end{document}